\documentclass[a4paper,11pt]{article}
\usepackage[latin1]{inputenc}
\usepackage[T1]{fontenc}
\usepackage[british,UKenglish,USenglish,american]{babel}
\usepackage{amsmath}
\usepackage{amsfonts}
\usepackage{hyperref}
\usepackage[T1]{fontenc}
\usepackage[latin1]{inputenc}
\usepackage{ntheorem}
\usepackage{theorem}
\usepackage{graphics}
\usepackage{makeidx}
\usepackage{fancyhdr}
\usepackage{hyperref}
\usepackage{verbatim}
\usepackage{bbm}
\usepackage{bm}
\usepackage{amssymb}
\usepackage{color}
\numberwithin{equation}{section}
\usepackage{amssymb}

\newcommand{\be}{\begin{equation}}
\newcommand{\ee}{\end{equation}}
\newcommand{\benn}{\begin{equation*}}
\newcommand{\eenn}{\end{equation*}}
\newcommand{\bea}{\begin{eqnarray}}
\newcommand{\eea}{\end{eqnarray}}

\newcommand{\beann}{\begin{eqnarray*}}
\newcommand{\eeann}{\end{eqnarray*}}

\newtheorem{theorem}{Theorem}[section]

\newtheorem{corollary}[theorem]{Corollary}
\newtheorem{lemma}[theorem]{Lemma}

\newtheorem{definition}[theorem]{Definition}
\theorembodyfont{\rm}

\newtheorem{remark}[theorem]{Remark}

\newtheorem{assumptions}[theorem]{Assumptions}

\newcommand{\qed}{\hfill $\Box$\smallskip}
\newcommand{\E}{\noindent{$\mathbb{E}$ \ }}

\usepackage{todonotes}

\def\R{\mathbb{R}}

\def\N{\mathbb{N}}
\def\Z{\mathbb{Z}}
\def\P{\mathbb{P}}
\def\E{\mathbb{E}}
\def\T{\mathbb{T}}

\def\P{\mathbb{P}}
\def\cA{\mathcal{A}}

\def\cD{\mathcal{D}}
\def\cE{\mathcal{E}}
\def\cF{\mathcal{F}}
\def\cG{\mathcal{G}}

\def\cK{\mathcal{K}}
\def\cL{\mathcal{L}}
\def\cM{\mathcal{M}}
\def\cN{\mathcal{N}}
\def\cO{\mathcal{O}}

\def\cR{\mathcal{R}}
\def\cS{\mathcal{S}}

\def\cU{\mathcal{U}}

\def\cW{\mathcal{W}}

\def\txtd{{\textnormal{d}}}

\def\txtD{{\textnormal{D}}}

\allowdisplaybreaks

\title{Convergence of the laws of finite-time Lyapunov exponents for stochastic partial differential equations in truncated Wasserstein distances}
\author{Alexandra Blessing Neam\c tu~\thanks{Alexandra Blessing Neam\c tu.  Department of Mathematics and Statistics, University of Konstanz,
Universit\"atsstra\ss{}e~10, 78464 Konstanz, Germany. E-Mail: alexandra.blessing@uni-konstanz.de}~~~~and~~~~Dirk Bl\"omker\thanks{Dirk Bl\"omker. Institut f\"ur Mathematik, Universit\"at Augsburg, Universit\"atsstra{\ss}e 12, 86135 Augsburg, Germany.~E-Mail: dirk.bloemker@math.uni-augsburg.de} }
\begin{document}
\maketitle

\begin{abstract}

 We study the approximation of the Wasserstein distance of the laws of finite-time Lyapunov exponents for stochastic
partial differential equations with dissipative cubic and quadratic nonlinearities near phase transitions.~Based on coming down from infinity estimates, we establish moment
bounds for the approximation of the dynamics close to a transition by a
stochastic differential equation called amplitude equation.~We also show that every
invariant measure of the rescaled SPDE has uniformly bounded moments
and concentrates near the critical subspace.~Under a Wasserstein
contractivity assumption for the Markov semigroup of the amplitude equation, we can approximate the invariant measure of the SPDE with the one of the amplitude equation.~Combining this approximation with estimates for the linearized dynamics,
we prove that the
laws of the finite-time Lyapunov exponents converge in a truncated Wasserstein distance.~We illustrate the results for
a Hopf bifurcation in the stochastic Swift-Hohenberg equation.

\end{abstract}

\section{Introduction}

We study the convergence of the laws of finite-time Lyapunov exponents (FTLE) in a truncated Wasserstein distance for stochastic partial differential equations (SPDEs) with both cubic and quadratic nonlinearities. More precisely, we consider the SPDE
\begin{equation}\label{spde:intro}
\begin{cases}
\partial_t u = \mathcal{A} u + \nu \mathcal{L} u + B(u,u) + F(u) + \sigma \partial_t W \\
u(0)=u_0 \in X,
\end{cases}
\end{equation}
where $X$ is a separable Hilbert space, $\cA$ is a linear operator,  $\nu$ denotes the distance towards the bifurcation, $F$ is a stable cubic $B$ is a quadratic nonlinearity, $\sigma$ denotes the intensity of the noise and $(W_t)_{t\geq 0}$ is an infinite-dimensional Brownian motion. The assumptions on the coefficients are stated in Section \ref{sec:2}.~Moreover, it is known that FTLE can change signs indicating a phase transition in a stochastic system, in comparison to the asymptotic top Lyapunov exponent. In particular, it is known that the top Lyapunov exponent is negative even if the deterministic equation exhibits a pitchfork \cite{CDLR17, BEN:23, BlNe:23,BB:25,BB:26} or a Hopf bifurcation \cite{DELR:18}. FTLEs can recover such transitions on finite-time scales, even if in the long-run trajectories synchronize in the presence of additive noise.~In our previous works \cite{BlNe:23,BB:25,BB:26}, we used amplitude
equations (AE) to approximate finite-time Lyapunov exponents  for
 SPDEs in order to detect phase transitions.

\paragraph{Literature.} Amplitude equations provide a finite-dimensional description of the
critical modes of an SPDE near a bifurcation \cite{Bl:07}. For SPDEs
with quadratic nonlinearities, the stable modes can contribute to the
effective drift of the amplitude equation, as shown in
\cite{BlHaPa:07,BB:26}. The approximation of invariant measures
by amplitude equations goes back to the multiscale expansion of
Bl\"omker and Hairer \cite{BlHa:04}. Here we use Wasserstein
contractivity of the amplitude equation to compare its invariant
measure with each invariant measure of the rescaled SPDE. Together
with estimates for the linearized dynamics, this comparison extends
the amplitude equation approximation to the laws of finite-time
Lyapunov exponents under stationary initial conditions. For the
Swift-Hohenberg example, the reduction connects the SPDE to the
stochastic Hopf normal form studied in \cite{DELR:18}, making it possible to detect a change in
finite-time stability even though the top Lyapunov exponent of the
amplitude equation remains negative.~Moreover,~\cite{B:25} used small-noise and large-shear
asymptotics to identify regimes of negative and positive top Lyapunov
exponents in the stochastic Hopf normal form.~Hopf bifurcations in infinite-dimensional systems have been studied through both the emergence of periodic patterns and the reduction to amplitude equations.~For example, for a deterministic two-species aggregation-diffusion system, \cite{GN:26} show that the loss of stability of the homogeneous state gives rise to a branch of time-periodic patterns and derive an explicit cubic Hopf coefficient that determines the direction and stability of the branch. For the Moore-Greitzer model with additive noise \cite{MNP:23} show that, near the deterministic Hopf bifurcation, the rescaled critical dynamics converge weakly to a two-dimensional diffusion.
 
\paragraph{Setting.} Here we consider the approximation via amplitude equations for stationary
solutions of the SPDE \eqref{spde:intro} which allows us to establish the convergence of the laws FTLEs in a Wasserstein distance. We first establish
$L^p(\Omega)$ estimates for the approximation of the critical dynamics by the
amplitude equation.~The dissipative cubic term also yields uniform
moment bounds for every invariant measure of the rescaled SPDE.~Under a contractivity assumption for the Markov semigroup of the amplitude equation, these
estimates yield an approximation in the $q$-Wasserstein distance $\cW_q$ of each invariant measure of the rescaled SPDE
by the invariant measure of the amplitude equation.~Combining this
with the approximation of the linearized dynamics and continuity
with respect to the initial law, we show that, for each fixed  time, the stationary FTLE laws of the
two equations become close in a truncated Wasserstein distance. This
comparison gives quantitative bounds on the probabilities of finite-time
contraction and expansion under any invariant measure of the SPDE.\\

A natural emerging question would be to compare stationary finite-time Lyapunov
exponent laws for SPDEs driven by additive fractional Brownian
motion. Finite-time amplitude reductions and Lyapunov estimates
under fractional forcing have been developed in
\cite{BlNe:22,BB:25}. At stationarity, the present state and the future
noise increments are coupled through the noise history. The
framework of~\cite{HairerOhashi07}, together with the ergodic theory for additive fractional noise~\cite{Hairer05}, provides a formulation in terms of joint laws of
the state phase incorporating the past of the noise.~Moreover,~\cite{LiSieber22}
establish quantitative Wasserstein convergence for a class of
fractional SDEs started from such joint laws, as well as a
slow--fast averaging principle. Related averaging and
homogenization results are available in~\cite{HairerLi20,HairerLi22}.
For the stationary comparison considered here, the main step
would be to obtain a mixing estimate for the fractional amplitude
equation that is uniform over the joint laws induced by stationary
SPDE solutions, and to combine it with a finite-time comparison of
the projected and linearized dynamics.~Another natural question would be to derive a stochastic Hopf amplitude
equation for singular SPDEs~\cite{BPZ:26} with a simple pair of complex
conjugate eigenvalues crossing the imaginary axis, and to
determine whether renormalization shifts the critical parameter
or modifies the cubic coefficient in the reduced equation.\\






In contrast to our previous works, \cite{BlNe:23,BB:25,BB:26} we derive sharp moment bounds for \eqref{spde:intro} together with its linearization.~All results in \cite{BlNe:23,BB:25,BB:26} rely on pathwise arguments.~The main novelty in comparison to our previous works consists in the following aspects. 

\paragraph{Main results.}
We study the SPDE \eqref{spde:intro} in the regime
$\nu=\sigma=\cO(\varepsilon^2)$. We rescale the SPDE as $u(t)=\varepsilon U(\varepsilon^2 t)$, where $T=\varepsilon^2 t$ represents a slow time scale. The evolution of the critical modes of $U$ is
described by a
finite-dimensional amplitude equation on the time scale
$T$. In this setting, we obtain.

\begin{enumerate}
\item \emph{Approximation of the dynamics.}
By Theorem~\ref{thm:us_uc}, the amplitude equation approximates
the critical component of the rescaled SPDE in $L^p(\Omega)$ for $p\in[1,\infty)$, with an error
of order $\varepsilon^{1-\kappa}$ for any $\kappa>0$. We also
compare the linearized dynamics of the SPDE, obtaining
logarithmic moment bounds in Theorem~\ref{thm:linear},

\item \emph{Approximation of invariant measures.}
The dissipative cubic term of~\eqref{spde:intro} yields a coming-down-from-infinity
estimate.~The main challenge here is to also incorporate quadratic terms.~By invariance, the resulting moment bounds apply to
every invariant measure of the rescaled SPDE as established in Theorem~\ref{attractivity}. Under each of these
measures, the stable component is of order $\varepsilon$ in $L^p(\Omega)$.
If the Markov semigroup associated to the amplitude equation is contractive in the $q$-Wasserstein distance $\cW_q$ (for $q\geq 1$), then every invariant measure of the rescaled
SPDE is approximated by the invariant measure of the AE in $\cW_q$. In particular, we show in Theorem \ref{thm:conv:w} that 
\[
    \cW_q(\mu^U,\mu^a)
    \le C_{q,\kappa}\varepsilon^{1-\kappa}.
\]
where $\mu^U$ is the invariant measure of the rescaled SPDE \eqref{spde:intro} and $\mu^a$ is the invariant measure of the amplitude equation.~This result is valid for any invariant measure of the SPDE. We only need stable cubic nonlinearities so that this is concentrated close to the bifurcation, no further assumptions on the invariant measure of the SPDE like attraction or uniqueness are necessary.~Furthermore,  we believe that a similar result for Burgers-type equations works if the invariant measure of the AE satisfies attractivity and the invariant measures of the SPDE scales the right way (see Theorem~\ref{attractivity} for a precise statement), which seems to be open for Burgers.


\item \emph{Convergence of the laws of FTLEs.} Theorem \ref{thm:conv:wasserstein} proves a convergence of the laws of the FTLEs in a truncated Wasserstein distance.~The rate is logarithmic but applicable to SPDEs with both quadratic and cubic nonlinearities.~More precisely, we show that 
\[
    \cW_{\mathrm{tr}}\!\left(
        \operatorname{Law}(\lambda_T^U(U_0)),
        \operatorname{Law}(\lambda_T^a(a_0))
    \right)
    \le \frac{C_T}{\log(1/\varepsilon)},
    \qquad U_0\sim\mu^U,\quad a_0\sim\mu^a .
\]
This rate can be improved provided that the SPDE has exponential moments, see Remark \ref{exp:moments}, and is further used to compare the probabilities of finite-time contraction
and expansion of the solution of \eqref{spde:intro}, indicating a phase transition. 
\item {\em Hopf bifurcation for the stochastic Swift-Hohenberg equation.} Theorem \ref{thm:swift-hohenberg-ftle} establishes finite-time Lyapunov exponents for the stochastic Swift-Hohenberg equation across a Hopf bifurcation. Writing
$\lambda_T^U=\lambda_T^U(U_0)$ and $\lambda_T^a=\lambda_T^a(a_0)$
for the stationary finite-time exponents, we have
\[
    \begin{aligned}
    \nu<0
      &\quad\Longrightarrow\quad
      \lambda_T^U\le\nu<0 \quad\text{almost surely},\\
    \nu>0
      &\quad\Longrightarrow\quad
      \liminf_{\varepsilon\downarrow0}
      \mathbb P(\lambda_T^U>0)
      \ge \mathbb P(\lambda_T^a>0)>0 .
    \end{aligned}
\]
The asymptotic top Lyapunov exponent of the amplitude equation
is negative in both regimes.~However, its deterministic counterpart has a limit cycle. Using the FTLEs we can capture a finite-time phase transition.
\end{enumerate}


\paragraph{Outline of the paper.}
In Section~\ref{sec:2} we derive the approximation of the SPDE with AE using coming down from infinity estimates and It\^o's formula to average out higher order terms. The coming down from infinity estimates
\cite{BlHa:04,MoWe:17} are used to obtain moment bounds for the rescaled
SPDE \eqref{spde:intro} uniformly in the initial condition
and the bifurcation parameter. By invariance, these bounds then hold
for every invariant measure of the rescaled SPDE, without assuming
any a-priori moment bounds on that measure.~Section~\ref{sec:3} considers
the corresponding linearized dynamics establishing a logarithmic bound on the solution of the linearization in Theorem \ref{o:v}. Section~\ref{sec:four} establishes moment and
concentration bounds for every invariant measure of the rescaled SPDE \eqref{spde:intro}.~Under a contraction assumption for the Markov semigroup associated to the amplitude equation, Theorem \ref{attractivity} entails an approximation result for the two invariant measures in $\cW_q$ in Theorem \ref{thm:conv:w}.~Section~\ref{sec:4} compares the laws of the FTLEs 
in a truncated Wasserstein distance. This, together with a stability result on the FTLEs (Theorem \ref{cont:1}  and Theorem \ref{continuity:2}) entails the convergence of the laws of the FTLEs of the SPDE to those of the AE in a truncated Wasserstein distance.~The logarithmic convergence rate can be improved under additional exponential moments of the SPDE which are not topic of this work. These results are further used in order to derive
bounds on the probabilities of finite-time contraction and expansion for the solution of the SPDE \eqref{spde:intro} quantifying a phase transition.~Section~\ref{sec:5} illustrates the results for a Hopf bifurcation in the
stochastic Swift-Hohenberg equation.\\

\paragraph{Acknowledgments.}~A. Blessing acknowledges funding by the DFG CRC/TRR 388 "Rough Analysis, Stochastic Dynamics and Related Fields" - Project ID 516748464.

\paragraph{AI Disclosure Statement.}~The authors used ChatGPT-6.2 solely to assist with text formulation, phrasing, and grammatical refinement to improve the readability of the manuscript. All core mathematical proofs, scientific content, and conceptual ideas were entirely self-developed by the authors. The authors have reviewed, edited, and take full responsibility for the final version of this work.


\section{Setting}\label{sec:2}

\begin{definition}\label{order}
For the $\cO$-notation here we use that random variable $M$ is $\cO(f)$ for a term $f$, if for all $p>1$ there is a constant $C_p>0$ such that $\E |M|^p \leq C_p f^p$. 
We also use the abbreviation that a random variable $M_\varepsilon$ is  $\cO(\varepsilon^{n-})$  if 
for all $\kappa>0$ we have $M_\varepsilon=\cO(\varepsilon^{n-\kappa})$.
\end{definition}

\begin{definition}
 We define for a family of random variables $M_\varepsilon$ that $M_\varepsilon =\cO_{\log}(1)$
 if for a constant $C>0$ we have $\E \ln(1+|M_\varepsilon|) \leq C $.
\end{definition}
Based on simple inequlities for positive numbers like  
$\ln(1+x) \leq x  $ and $1+xy \leq (1+x)(1+y)$ which implies that  $\ln(1+xy) \leq  \ln(1+x) + \ln(1+y)$
we can show the following properties.
\begin{lemma}\label{ordnung}
    We have \begin{itemize}
    \item  $M_\varepsilon=\cO(\delta_\varepsilon)$ then $M_\varepsilon = \delta_\varepsilon \cO_{\log}(1)$.
    Especially, if $M_\varepsilon=\cO(1)$ then $M_\varepsilon =\cO_{\log}(1)$.  
    \item $M^{(i)}_\varepsilon=\cO_{\log}(1)$ then 
    $M^{(1)}_\varepsilon M^{(2)}_\varepsilon = \cO_{\log}(1)$
    and $M^{(1)}_\varepsilon+M^{(2)}_\varepsilon = \cO_{\log}(1)$.
\end{itemize}
\end{lemma}

\begin{lemma} \label{lem:truncWlogMom}
For $\delta_\varepsilon\searrow0$ and 
     for a family of random variables $M_\varepsilon$ we have that $M_\varepsilon = \delta_\varepsilon\cO_{\log}(1)$. Then
     \[
     \E |M_\varepsilon|\wedge1  \to 0 \quad  \text{for } \varepsilon\to0 .
     \]
    
\end{lemma}
\begin{proof}
We observe the following simple inequality for $x>0$, which follows from concavity and monotonicity of the logarithm
\[
x\wedge1 \leq \frac{\ln(1+x/\delta_\varepsilon)}{\ln(1+1/\delta_\varepsilon)} 
\]
which implies the proof.
\end{proof}

\begin{remark}
      The previous lemma is essential to obtain the convergence of finite-time Lyapunov exponents in a truncated Wassertein distance, see Theorem~\ref{wasserstein:spde} for the precise statement. Even if the order of convergence is logarithmic, we can obtain such a result for SPDEs with both cubic and quadratic nonlinearities.  
\end{remark}

\subsection{Assumptions}
We consider the SPDE on a separable Hilbert space $X$
\begin{equation}\label{spde}
\begin{cases}
\partial_t u = \mathcal{A} u + \nu \mathcal{L} u + B(u,u) + F(u) + \sigma \partial_t W \\
u(0)=u_0 \in X.
\end{cases}
\end{equation}


\begin{assumptions}
    We assume the existence of maximal local solution of~\eqref{spde}, which is an $X$-valued continuous process $u$ defined for times up to stopping time $\tau^\text{ex}$  satisfying the variation of constants formula for $t\in [0,\tau^\text{ex})$
    \begin{align}\label{mild:sol}
        u(t)&= e^{tA} u_0 + \nu \int_0^t e^{A(t-s)}\cL u(s)~\txtd s + \int_0^t e^{A(t-s)}B(u(s),u(s))~\txtd s\\
        &+ \int_0^t e^{A(t-s)} F(u(s))~\txtd s+ \sigma \int_0^t e^{A(t-s)}~\txtd W_s,~~t>0,
    \end{align}
    such that with probability one either $\tau^\text{ex}=\infty$ or $\|u(t)\|_X \to \infty $  for $t\nearrow \tau^\text{ex}$ in $X$.
\end{assumptions}

Under suitable assumptions on the coefficients, we will show in Theorem \ref{thm:mom:u} using coming down from infinity estimates that the solution of \eqref{spde} exists globally.~We first make the following standard assumptions on the linear operators $\cA$ and $\cL$, on the quadratic non-linearity $B$, on the cubic nonlinearity $F$ and on the noise. 
Under these assumptions, the existence of maximal local solution follows usually by standard fixed-point arguments, but we omit the details here. 

\begin{assumptions}\label{a} (Differential operator $\cA$)
The linear operator $A$ generates a compact analytic semigroup $(e^{tA})_{t\geq 0}$ on $X$. 
 Moreover, it is symmetric, non-positive and has a finite-dimensional kernel  which we denote by $\cN$. 
 We define the projection  $P_c$ onto $\cN$, set $P_s=\text{Id}-P_c$ and obtain that $X=\cN\oplus \cS$, where $\cS$ stands for the range of $P_s$. 

We further assume that there exists another Hilbert space $Y$ such that $X\hookrightarrow Y$ densely and that we can extend the semigroup $(e^{tA})_{t\geq 0}$ to a semigroup on $Y$. Moreover, we assume that for every $t>0$, $e^{tA}$ is a bounded operator from $Y$ to $X$ such that for some $\alpha\in[0,1)$ we have
\[ \|P_s e^{tA}y\|_X\leq M (1+t^{-\alpha}) \|y\|_Y, \text{ for all } t>0 \text{ and }y\in Y.  \]

We assume that $P_s$ commutes with $\cA$. Furthermore, we extend $P_c$ and $P_s$ to $Y$. Moreover, we assume that $P_c$ is orthogonal and that $P_c \cL \cN =  \{0\}$ which holds for example if $P_s$ commutes with $\cL$ as requested. 
Moreover, we impose that we can extend
\[
A_s^{-1}:\cS \cap Y \to \cS \cap X 
\]
as a bounded operator.

We finally assume that the semigroup is exponentially stable on $\cS$ which means that there exists $\mu>0$ such that 
\[ 
\|e^{tA} P_s\|_{\cL(X)}\leq e^{-t\mu},~~\text{ for all } t\geq 0. 
\]
and moreover,
\begin{align}\label{a:diss}
    \langle \cA u , u\rangle_{Y,Y^*} \leq -c_A \|P_s u\|^2_{Y^*}, \text{ for a constant } c_A>0.
\end{align}
\end{assumptions}


\begin{assumptions}(Differential operator $\cL$) We assume that $\cL: X\to Y$ is a lower order differential operator such that $\|L x\|_Y\leq C \|x\|_X$ for a constant $C>0$. Moreover $\cL_s:\cN \to \cN^\perp$, which holds in particular if $\cL$ commutes with $P_s$. Therefore we assume that $P_s$ commutes with $\cL$.


\end{assumptions}

\begin{assumptions}\label{b}(Quadratic Nonlinearity)
We assume that $B:X\times X\to Y$ is a bilinear continuous symmetric map, i.e. $B(u,v)=B(v,u)$ and there exists a constant $C_B>0$ such that
\[ \|B(u,v)\|_Y \leq C_B \|u\|_X \|v\|_X. 
\]
We set $B(u):=B(u,u)$, $B_s=P_s B$, $B_c=P_cB$ and assume that $B_c(\cdot,\cdot)=0$ on $\cN\times\cN$.

Moreover, we impose that the quadratic term is Burgers-like 
\begin{align}\label{cancel}
   \langle B(u,u), u \rangle_{Y,Y^*} =0 
   \quad\text{and}\quad
   B_c(a,a)=0, \text{ for } a\in \cN.
\end{align}
\end{assumptions}

We further set 
\[\cG(a):=-P_cB(a,A_s^{-1}B_s(a,a))= -B_c(a,A^{-1}_sB_s(a,a)).\] 


\begin{assumptions}\label{cubic}(Cubic Nonlinearity) We assume that the mapping $F: X^3 \to Y$
is a stable cubic (i.e.\ trilinear and bounded) nonlinearity with
%
\begin{equation}
\label{e:stableF}
\langle F(u)-F(v), u-v\rangle_{Y,Y*}
\leq - c_F\|u-v\|_X^4  ,\quad \mbox{ for } u,v \in X
\end{equation}
for a positive constant $c_F>0$,
where we use $F(u)=F(u,u,u)$ and 
\begin{equation}\label{e:cubic}
    \|F(u,v,w)\|_Y\leq C_F\|u\|_X\|v\|_X\|w\|_X, \quad \mbox{ for } u,v,w \in X.
\end{equation}
\end{assumptions}
Note that by \eqref{e:stableF} we also have 
\begin{equation}
\label{e:stableF2}
\langle F(u), u \rangle 
\leq - c_F\|u\|_X^4  ,\quad \mbox{ for } u \in X.
\end{equation}

\begin{assumptions}\label{stable}(Stability on $\cN$)
Define for $a\in\cN $
\[
\cF_c(a) = 2\cG(a) + F_c(a).
\]
We assume that for some $\delta>0$, there is a constant $C>0$ depending on $\delta$ such that for all $a, b\in \cN$ 
\begin{equation}\label{sign}
\langle \cF_c(a+b) ,a\rangle 
\leq -c\|a+b\|^4_{\cN} + C\|a+b\|^3_\cN\|b\|_\cN
\leq - \delta\|a\|^4_\cN + C_\delta \|b\|^4_\cN.
\end{equation}
Moreover,
\begin{equation}\label{sign2}
\langle \cF_c(a) - \cF_c(b) ,a-b\rangle 
\leq -c\|a-b\|^4_{\cN}.
\end{equation}

Note that a trilinear map is Frechet-differentiable and that by \eqref{e:stableF}, we have 
\[
\langle DF(u)h, h\rangle 
\leq 0  ,\quad \mbox{ for } u,h \in X.
\]
In particular, we have that  $\langle D \cF_c(a)b, b \rangle\leq 0$.  
\end{assumptions}

\begin{assumptions}\label{n}(Noise)
 We assume that $(W(t))_{t\geq 0}$ is a cylindrical Wiener process on a probability space $(\Omega,\mathcal{F},\mathbb{{P}})$ with covariance operator $Q\in \cL(X)$. Moreover, $W_c:=P_cW$ is a Wiener process on $\cN$ with covariance operator $P_cQ P^*_c$ and $W_s:=P_sW$ is a Wiener process on $\cS$ with covariance operator $P_s Q P^*_s$. We further assume that $W_c$ and $W_s$ are independent and that $A^{-1}_s W_s$ is a Wiener process in $X$ with covariance operator $A_s^{-1}P_s Q P_s^* (A_s^{-1})^*$. \textcolor{black}{This means that we \textcolor{black}{assume } 
\begin{align}\label{sum:s}
  \text{tr}(A_s^{-1} Q_s A_s^{-1})  =\| A^{-1}_s Q_s^{1/2}\|^2_{\cL_2(X)}=\sum\limits_{k=1}^\infty \|A^{-1}_sQ^{1/2}_se_k\|^2_X<\infty.
\end{align} }
\textcolor{black}{Here $\cL_2(X)$ denotes the space of Hilbert-Schmidt operators on $X$ and $(e_k)_{k\in\N}$ is an arbitrary orthonormal basis of $X$. }
\textcolor{black}{Since $W_c$ is a Wiener-process on $\cN$, we know that }
\begin{align}\label{sum:c}
   \textcolor{black}{\text{tr}(Q_c)}= \sum\limits_{k=1}^\infty \|Q^{1/2}_c e_k\|^2_X<\infty.
\end{align}



\end{assumptions}

\begin{assumptions}\label{o:z}
The stochastic convolution
\[ Z(t):=\int_0^t e^{\cA(t-s)}~\txtd W(s)\]
is well-defined and has continuous trajectories in $X$.
\end{assumptions}
We further introduce the rescaled Ornstein-Uhlenbeck process 
where 
\[
\tilde{Z}_\varepsilon(T):= \int_0^T e^{\varepsilon^{-2}(T-S)\cA}\txtd \tilde{W}(S).  
\]
 We further define the projections
 \[ \tilde{Z}_{c,\varepsilon}(T):=  \tilde{W}_c(T)  \quad\text{ and }\quad \tilde{Z}_{s,\varepsilon}(T):= \int_0^T e^{\varepsilon^{-2}(T-S)\cA_s}\txtd \tilde{W}(S), \]
 for a rescaled Brownian motion $\tilde{W}(T)=\varepsilon W(T \varepsilon^{-2})$. 
Obviously, the first term is of order $\cO(1)$, since 
\[ \E \sup\limits_{T\in[0,T_0]} \|\tilde{Z}_{\varepsilon,c}(T)\|^p \leq C_p (T^{p/2}_0) (\text{tr}(Q_c))^{p/2}.  \]
For the second term, one can show using the factorization lemma that
\[ \E \sup\limits_{T\in[0,T_0]} \|\tilde{Z}_{\varepsilon,s}(T)\|^p \leq C_{p,T_0} \varepsilon^{p(1-\kappa)}, \]
for a small $\kappa>0$ which shows that 
\begin{lemma}
 \[ \sup\limits_{T\in[0,T_0]} \|\tilde{Z}_{\varepsilon,s}(T)\|_X=\cO(\varepsilon^{1-}).\]   
\end{lemma}

For the supremum outside the expectation, we obtain the following better bound.

\begin{lemma}\label{mom:ze} We have
  \[ \sup\limits_{T\in[0,T_0]} \E \|\tilde{Z}_{\varepsilon,s}(T)\|_X^p \leq C_p \varepsilon^p.\] 
\end{lemma}
\begin{proof}
By the It\^o isometry we get
\begin{align*}
    \E \|P_s \tilde{Z}_\varepsilon(T)\|^2_X&= (\sigma \varepsilon^{-2}) \varepsilon^2 \int_0^{T/\varepsilon^2} \|e^{r\cA_s Q_s^{1/2} } \|_{\cL_2(X)} \txtd r\\
    & \leq C \varepsilon^2.
\end{align*}
Since $P_s \tilde{Z}_\varepsilon$ is Gaussian we can bound all $p\geq 1$ moments by 
\[ \E \| P_s \tilde{Z}_\varepsilon(T)\|^p \leq C_p \varepsilon^{p}.  \]
Taking the sup over $\varepsilon\in(0,\varepsilon_0]$ proves the claim. In particular, we further get 
\begin{align}\label{integrated:bound}
    \E \Big(\int_0^{T_0} \varepsilon^{-1} \| P_s \tilde{Z}_\varepsilon(T)\|_X\txtd T\Big)^p \leq T_0^p  \sup\limits_{T\in[0,T_0]} \E \| \varepsilon^{-1}\tilde{Z}_\varepsilon(T) \|^p_X \leq C_{p,T_0}.
\end{align}
\end{proof}

\subsection{Rescaling and moment bounds} 

We assume that $\nu\varepsilon^{-2}=\sigma\varepsilon^{-2}=\cO(1)$. 
We rescale the SPDE \eqref{spde} to the slow-time scale, i.e. setting $u(t)=\varepsilon U(t\varepsilon^2)$ we obtain for a rescaled Wiener process $\tilde{W}$
 \begin{equation}
    \label{e:SPDE}
   \partial_T U = \varepsilon^{-2}\mathcal{A} U + \varepsilon^{-2}\nu \mathcal{L} U + \varepsilon^{-1}B(U,U) + F(U) + \varepsilon^{-2}\sigma \partial_T \tilde{W} . 
\end{equation}

For \[ \overline{Z}_\varepsilon(T):= \sigma\varepsilon^{-2} \int_0^T e^{\varepsilon^{-2}(T-S) \cA } \txtd \tilde{W}(S) , \]
we can derive the following moment bound from Lemma~\ref{mom:ze} 
\begin{equation}\label{need:assumption}
    \sup\limits_{\varepsilon\leq \varepsilon_0} \E \sup\limits_{T\in[0,T_0]}\|\overline{Z}_{\varepsilon}(T)\|^q_{X} <\infty 
\end{equation}
for all $q\in\N$ and for all $T_0>0$. 

Again from Lemma~\ref{mom:ze}, we infer that 
\begin{equation}\label{need:assumption2}
    \sup\limits_{\varepsilon\leq \varepsilon_0}  \sup\limits_{T\in[0,T_0]} \varepsilon^{-1}\E \|P_s\overline{Z}_{\varepsilon}(T)\|^q_{X} <\infty 
\end{equation}

We next state two key auxiliary results.

\begin{lemma}[Comming down from infinity-I]\label{ode:lemma}
Let $x$ be a differentiable  real-valued function, 
such that for positive $\alpha$ and $\beta\geq0$
\[ x' \leq -\alpha x^2 + \beta, \qquad x(0)=x_0.\]
Then we obtain the following upper bound independent of the initial datum
\[x(t) \leq \max\Big\{ \sqrt {\frac{2\beta}{\alpha}} ,\  \frac{2}{\alpha t }\Big\}.\] 
\end{lemma}


\begin{proof}
First, by checking the sign of the rhs of the ODE, 
if $x_0\leq \sqrt{\beta/\alpha}$, then  $x(t)\leq \sqrt{\beta/\alpha}$ for all $t>0$.
Moreover, if $x_0 > \sqrt{\beta/\alpha}$, then  $x(t)\leq x_0$ for all $t>0$.

Finally, for $x \geq \sqrt {2\beta / \alpha}$ we have 
\[x' \leq -\alpha x^2/2 \] 
and thus by integrating 
\[ x(t) \leq \frac{1}{\frac{\alpha}{2}t+\frac{1}{x_0}} \leq \frac{2}{\alpha t}\]
which yields the claim. \qed
\end{proof}

\begin{lemma}[Comming down from infinity-II]\label{ode:lemma2}
Let $x$ be a differentiable  real-valued function, 
such that for positive $\alpha$ and non-negative integrable function $k$
\[ x' \leq -\alpha x^2 + k, \qquad x(0)=x_0.\]
Then we obtain the following upper bound independent of the initial datum with a constant depending only on $\alpha$ for all $t>0$
\[x(t) \leq   \frac{4}{\alpha t} + 
C\int_0^t k(s) \txtd s
 .\] 
\end{lemma}

\begin{proof}
 Define 
 \[y(s)=x(s)-\int_0^s k(\tau)\txtd\tau\]
 then for all $s\leq t$
 \[
 y'(s)\leq -\alpha x^2(s) = -\frac{\alpha}2 y^2(s) +3 \Big(\int_0^t k(\tau) \txtd \tau\Big)^2.
 \]
 By Lemma \ref{ode:lemma} we have 
 \[
 y(s) \leq \frac{4}{\alpha s} + 
 \left(\frac{12}\alpha\right)^{1/2} \int_0^t k(\tau) \txtd \tau.
 \]
 Evaluating at $s=t$ yields the claim. \qed
\end{proof}

The following theorem is based on coming down from infinity estimates, see for example \cite{BlHa:04} or \cite{MoWe:17}.

\begin{theorem}\label{thm:mom:u} 
Any maximal local solution of \eqref{e:SPDE} exists globally  and $\|U(T)\|_X=\cO(1)$ for all $T>0$. Moreover, 
if  $\|U(0)\|_X=\cO(1)$, then $\sup_{T\in[0,T_0]}\|U(T)\|_X=\cO(1)$ for all $T_0>0$.
\end{theorem}

\begin{proof}
The proof relies on energy estimates and Lemma \ref{ode:lemma}.
From
\[ \txtd  U = [\varepsilon^{-2}\cA U + \nu \varepsilon^{-2} \cL U + \varepsilon^{-1} B(U,U) + F(U) ]\txtd T + \sigma \varepsilon^{-2} \txtd \tilde{W}(T) \]
using the substitution
$\overline{U}:=U-\overline{Z}_\varepsilon$ we get
\[ \partial_T \overline{U} = \varepsilon^{-2} \cA\overline{U} + \nu \varepsilon^{-2} \cL(\overline{U}+\overline{Z}_\varepsilon) +\varepsilon^{-1} B(\overline{U}+\overline{Z}_\varepsilon, \overline{U}+\overline{Z}_\varepsilon) + F(\overline{U}+\overline{Z}_\varepsilon) \]
We now perform energy estimates in $X$. In the following $\langle \cdot, \cdot \rangle$ stands also for the duality pairing $\langle \cdot, \cdot \rangle_{Y, Y^*}$. 
\textcolor{black}{By standard PDE theory, one can show that $\overline{U}\in L^2((0,T);Y^*))\cap C([0,T];X)$ and that $\partial_t \overline{U} \in L^2((0,T);Y)). $}
We have
\begin{align*}
    \frac{1}{2} \frac{\txtd}{\txtd T} \|\overline{U}\|^2_X &=\varepsilon^{-2} \langle \cA \overline{U}, \overline{U}\rangle + \nu \varepsilon^{-2} \langle \cL(\overline{U} +\overline{Z}_\varepsilon,\overline{U} ) \rangle +\varepsilon^{-1} \langle B(\overline{U} + \overline{Z}_\varepsilon, \overline{U}+\overline{Z}_\varepsilon ), \overline{U} \rangle\\
    & +\langle F(\overline{U} +\overline{Z}_\varepsilon ), \overline{U} \rangle.
\end{align*}
The first term entails due to \eqref{a:diss}%
\begin{align*}
\langle \cA \overline{U}, \overline{U} \rangle & \leq -c_A  \|\overline{U}_s\|^2_{Y^*} 
 \end{align*} 
Note that by the equivalence of norms on the finite dimensional space $\cN$ we can bound any norm on $\overline{U}_c$ by the $X$-norm.
Furthermore, we know that $\nu\varepsilon^{-2}=\cO(1)$ and that 
\begin{align*}
    | \langle \cL( \overline{U} +\overline{Z}_\varepsilon, \overline{U} )  \rangle  | & \leq C \|\overline{U}+\overline{Z}_\varepsilon\|_X \|\overline{U_s}\|_{Y^*}
    +C\|\overline{U}+\overline{Z}_\varepsilon\|_X\|\overline{U}_c\|_X \\
    & \leq \frac{c_A}{6} \varepsilon^{-2} \|\overline{U}_s\|^2_{Y^*}
    + C (1+\varepsilon^2) (\|\overline{Z}_\varepsilon\|^2_X+  \|\overline{U}\|^2_X )
    \\
     &\leq \frac{c_A}{6} \varepsilon^{-2} \|\overline{U}\|^2_{Y^*} +\frac{c_F}{8} \|\overline{U}\|^4_{X} + C \|\overline{Z}_\varepsilon\|^2_X+ C .
\end{align*}
The estimate for the cubic term is straightforward as it is trilinear and stable, using \eqref{e:cubic} for the error terms. We have, by using Young's inequality,
\begin{align*}
    \langle F (\overline{U}+\overline{Z}_\varepsilon), \overline{U}  \rangle& 
    = 
    \langle F(\overline{U}+\overline{Z}_\varepsilon) - F(\overline{Z}_\varepsilon), \overline{U} \rangle +\langle F(\overline{Z}_\varepsilon), \overline{U}\rangle \\
    & \leq - c_F \| \overline{U} \|^4_X 
    + C \|\overline{Z}_\varepsilon\|^3_X \|\overline{U}_s\|_{Y^*}
    + C \|\overline{Z}_\varepsilon\|^3_X \|\overline{U}\|_{X}  \\
    & \leq - \frac{c_F}2 \|\overline{U}\|^4_X   
    + \frac{c_A}{6} \varepsilon^{-2} \|\overline{U}\|^2_{Y^*} 
    + C \|\overline{Z}_\varepsilon\|^4_X
    + C \varepsilon^2\|\overline{Z}_\varepsilon\|^6_X.
\end{align*}

We now estimate the quadratic term and use that
\begin{align*}
\langle B(\overline{U}+\overline{Z}_\varepsilon),\overline{U} \rangle 
=  \langle B(\overline{U},\overline{U}),\overline{U} \rangle
& +2\langle B(\overline{U},\overline{Z}_\varepsilon),\overline{U}_s \rangle 
+ \langle B(\overline{Z}_\varepsilon,\overline{Z}_\varepsilon),\overline{U}_s \rangle \\
&+2\langle B(\overline{U},\overline{Z}_\varepsilon),\overline{U}_c \rangle 
+ \langle B(\overline{Z}_\varepsilon,\overline{Z}_\varepsilon),\overline{U}_c \rangle
.
\end{align*}
We know by assumption that 
$\langle B(\overline{U},\overline{U}),\overline{U} \rangle=0$ and have to estimate only the four other terms above. 
We use the properties of the quadratic form together with Young's inequality (as for the cubic term) to get  
\begin{align*}
\langle \varepsilon^{-1} B(\overline{U},\overline{Z}_\varepsilon),\overline{U}_s \rangle 
& \leq C\|\overline{U}\|_X \|\overline{Z}_\varepsilon\|_X \cdot\varepsilon^{-1}\|\overline{U}_s\|_{Y^*} \\  
& \leq C \|\overline{U}\|^2_X \|\overline{Z}_\varepsilon\|^2_X  + \frac{c_A}6 \varepsilon^{-2}\|\overline{U}_s\|^2_{Y^*} \\
& \leq \frac{c_F}8 \|\overline{U}\|^4_X  + C \|\overline{Z}_\varepsilon\|^4_X  + \frac{c_A}6  \varepsilon^{-2}\|\overline{U}_s\|^2_{Y^*}.
\end{align*}
Similarly
\begin{align*}
\langle \varepsilon^{-1} B(\overline{Z}_\varepsilon,\overline{Z}_\varepsilon),\overline{U}_s \rangle 
& \leq C\|\overline{Z}_\varepsilon\|^2_X \cdot \varepsilon^{-1}\|\overline{U}_s\|_{Y^*} \\  
& \leq C \|\overline{Z}_\varepsilon\|^4_X  + \frac{c_A}{6}\varepsilon^{-2}\|\overline{U}_s\|^2_{Y^*}. 
\end{align*}

For the third term we use that $B_c$ is $0$ on $\cN$
and that the norm in $Y^*$ dominates the $X$ norm
\begin{align*}
\langle \varepsilon^{-1} B(\overline{U},\overline{Z}_\varepsilon),\overline{U}_c \rangle 
&= \langle \varepsilon^{-1} B_c(\overline{U},\overline{Z}_\varepsilon),\overline{U}_c \rangle 
= \langle \varepsilon^{-1} B_c(\overline{U},P_s\overline{Z}_\varepsilon),\overline{U}_c \rangle  +
\langle \varepsilon^{-1} B_c(\overline{U}_s,P_c\overline{Z}_\varepsilon),\overline{U}_c \rangle \\
& \leq \frac{c_F}{8}\|U\|_X^4 + C \varepsilon^{-2} \|P_s\overline{Z}_\varepsilon\|^2 + \frac{c_A}{6}\varepsilon^{-2}\|\overline{U}_s\|^2_{Y^*}
+ C\|\overline{Z}_\varepsilon\|^4_X 
\end{align*}

The final term gives 
\begin{align*}
\langle \varepsilon^{-1} B(\overline{Z}_\varepsilon,\overline{Z}_\varepsilon),\overline{U}_c \rangle 
&= \langle \varepsilon^{-1} B_c(\overline{Z}_\varepsilon,\overline{Z}_\varepsilon),\overline{U}_c \rangle 
= \langle \varepsilon^{-1} B_c(P_c\overline{Z}_\varepsilon,P_s\overline{Z}_\varepsilon),\overline{U}_c \rangle  +
\langle \varepsilon^{-1} B_c(P_s\overline{Z}_s,P_s\overline{Z}_\varepsilon),\overline{U}_c \rangle \\
& \leq \frac{c_F}{8}\|\overline{U}\|_X^4 + C \varepsilon^{-2} \|P_s\overline{Z}_\varepsilon\|^2 
+ C\|\overline{Z}_\varepsilon\|^4_X .
\end{align*}

Putting all the previous estimates together, we get a differential inequality of the following form for positive constants $c_F$ (reflecting the dissipativity of $F$) and $c_A$ (reflecting the dissipativity of $\cA$)
\begin{align}
\frac12
    \frac{\txtd}{\txtd T} \|\overline{U}\|^2_X 
    \leq -\frac{c_F}8 \|\overline{U}\|^4_X -\frac{c_A}{6}\varepsilon^{-2}\|\overline{U}_s\|^2_{Y^*} + C{K}_\varepsilon,
\end{align}
where 
\textcolor{black}{\[K_\varepsilon(T):= 1  +  \|  \overline{Z}_\varepsilon(T) \|^4_{X} + \varepsilon^{2}\|\overline{Z}_\varepsilon(T) \|^6_{X} +\varepsilon^{-2} \|  P_s \overline{Z}_\varepsilon(T) \|^2_{X} , \]}
for which we can control the moments by  \eqref{need:assumption} and \eqref{need:assumption2}. 

This further results in 
\begin{align}\label{diff:ineq:final}
    \frac{\txtd}{\txtd T} \|\overline{U}(T)\|^2_X \leq - \frac{c_F}8 \|\overline{U}(T)\|^4_X  +K_\varepsilon,
\end{align}

for which we can apply the ODE Lemma \ref{ode:lemma2} which allows us to get a moment bound independent of the initial datum for $T>0$.

Applying Lemma~\ref{ode:lemma2} to \eqref{diff:ineq:final} with
$x=\|\overline U\|_X^2$ and $K=K_\varepsilon$ gives
\[
    \|\overline U(T)\|_X^2
    \le \frac{32}{c_F T}+C\int_0^{T} K_\varepsilon(S) \txtd S,
\]
so for all $T>0$ we have $\|\overline U(T)\|_X=\cO(1)$.

This proves the statement by \eqref{integrated:bound} since $U=\overline{U}+\overline{Z}_\varepsilon$. 

\qed\end{proof}

\subsection{Splitting}

For $U_c \in\cN$ and $ U_s\in\cS$ we make the ansatz $U=U_c+\varepsilon U_s$.
Therefore we get that
\begin{align}
&\txtd U_c = [\nu\varepsilon^{-2} \cL_c U_c 
+ \textcolor{black}{\nu\varepsilon^{-1} \cL_c U_s} +\varepsilon^{-1} B_c(U_c+\varepsilon U_s) + \textcolor{black}{F_c(U_c+\varepsilon U_s)} ]~\txtd T + \varepsilon^{-2}\sigma \txtd  \tilde{W}_c(T)\label{Uc}\\
&\txtd U_s = \varepsilon^{-2}[\cA_s U_s +  \textcolor{black}{\frac{\nu}{\varepsilon} \cL_s U_c} + \nu \cL_s U_s + B_s( U_c+\varepsilon U_s)+ \textcolor{black}{ \varepsilon F_s(U_c+\varepsilon U_s)}]~\txtd T +\sigma\varepsilon^{-3} \txtd \tilde{W}_s(T), \label{Us}
\end{align}
where $(\tilde{W}_c(T))_{T\in[0,T_0]}$  on $\cN$ and $(\tilde{W}_s(T))_{T\in[0,T_0]}$ on $\cS$ are rescaled Brownian motions for a fixed $T_0$. 
Note that $\frac{\nu}{\varepsilon}\cL_sU_c=0$ by assumption.

\begin{theorem}\label{thm:us_uc} Fix $T_0>0$. 
Let $u$ be a solution of the SPDE~\eqref{spde} such that $\|U_s(0)\|=\cO(1)$ and $\|U_c (0)\|=\cO(1)$. Then 
\[ \sup\limits_{T\in[0,T_0]} \|U_c(T)\| =\cO(1)\qquad \sup\limits_{T\in[0,T_0]} \|U_s(T)\| = \cO( \varepsilon^{0-}).
\]



\end{theorem}

\begin{proof}
First, we observe that  $U(0)=U_c(0)+\varepsilon U_s(0)$. Therefore, according to Theorem \ref{thm:mom:u} we have that $\sup\limits_{T\in[0,T_0]}\|U(T)\|_X=\cO(1)$. 
Since $U_c=P_cU$ we get that 
\[ \sup_{T\in[0,T_0]} \|U_c(T)\|_X \leq \sup\limits_{T\in[0,T_0]} \|U(T)\|_X=\cO(1). \]
We now show the bound for the stable modes relying on the mild formulation for \eqref{Us}, i.e.
\begin{align*}
    U_s(T) &= e^{\varepsilon^{-2} T \cA_s }U_s(0) +  \varepsilon^{-2} \int_0^T e^{\varepsilon^{-2} (T-S)\cA_s } \Big[ \frac{\nu}{\varepsilon} \cL_s U + B_s(U) +\varepsilon F_s(U)  \Big]\txtd S +\sigma \varepsilon^{-3} \tilde{Z}_{\varepsilon,s}(T),
\end{align*}
where 
\[
\tilde{Z}_{\varepsilon,s}(T)= \int_0^T e^{\varepsilon^{-2}(T-S)\cA_s }\txtd \tilde{W}_s(S).  
\]
We use that $\sigma\varepsilon^{-3}\tilde{Z}_{\varepsilon,s}(T)$ is of order $\varepsilon^{0-}$.

Our proof also used the bound $\sup_{T\in[0,T_0]}\| U(T)\|_X = \cO(1)$  together with the exponential stability of the semigroup.
In particular for 
\[f:=\frac{\nu}{\varepsilon} \cL_s U + B_s(U) +\varepsilon F_s(U),
\]
we can easily compute
\[ \sup_{T\in[0,T_0]}\|f(T)\|_Y = \cO(1)\]
and
\begin{align*}
   & \varepsilon^{-2} \Big\| \int_0^T e^{\varepsilon^{-2} (T-S) \cA_s}f(S)\txtd S \Big\|_X\\
& \leq  C \varepsilon^{2\alpha-2} \int_0^T (T-S)^{-\alpha} e^{-\mu (T-S)\varepsilon^{-2}} \|f(S)\|_Y \txtd S\\
& \leq C \sup\limits_{S\in[0,T]}\|f(S)\|_Y \varepsilon^{2\alpha-2} \int_0^T (T-S)^{-\alpha} e^{-r(T-S)\varepsilon^{-2}}\txtd S\\
& \leq C \sup\limits_{S\in[0,T]}\|f(S)\|_Y  \int_0^\infty r^{-\alpha} e^{-\mu r}\txtd s.
\end{align*}
Above, we used the substitution $r=(T-S)\varepsilon^{-2}$.
Based on this, we conclude that $\sup_{[0,T_0]}\|U_s(T)\|_X=\cO(\varepsilon^{0-})$. 
\qed\end{proof}


For later use, we state the following result characterizing the term, where the largest error contribution comes from.

\begin{corollary}\label{cor:lucky}
    Under the assumptions of Theorem \ref{thm:us_uc} we have 
    \[\sup_{[0,T_0]}\|U_s(T) - \sigma\varepsilon^{-3}\tilde{Z}_\varepsilon(T)\| =\cO(1)
    \qquad \text{and}\qquad  \forall p\geq1\ : \
    \int_0^{T_0}\|U_s(S)\|^p\txtd S =\cO(1) .\]
\end{corollary}
The first bound follows directly, 
as the OU-process is the worst term in the previous theorem.
For the second one, we use that the bounds on the  integrated Ornstein-Uhlenbeck process are of order one. 


\subsection{Amplitude Equation}

 We get the abstract amplitude equation

 \begin{equation}
    \label{e:AE}
    \partial_T a = \nu \varepsilon^{-2} \cL_c (a) + \underbrace{2 \cG(a)+ F_c(a)}_{:=\cF_c(a)} + \sigma \varepsilon^{-2}\partial \tilde{W}_c(T)
\end{equation}
where $(\tilde{W}_c(T))_{T\in[0,T_0]}$ is a rescaled Brownian motion. 

\begin{lemma}\label{o:ae}
    If $a(0)=\cO(1)$ then
    the solution of the amplitude equation~\eqref{e:AE} is of order $\cO(1)$ on $[0,T_0]$. 
\end{lemma}
\begin{proof}
 We use that $\nu\varepsilon^{-2}=\cO(1)$ respectively $\sigma\varepsilon^{-2}=\cO(1)$ together with the sign condition on $\cF_c$~\eqref{sign}. More precisely, subtracting $\varepsilon^{-2}\sigma\tilde{W}_c$ from~\eqref{e:AE} we obtain for $\tilde{a}=a-\varepsilon^{-2}\textcolor{black}{\sigma\tilde{W}_c}$
    \[ \partial_T \tilde{a} =\nu \varepsilon^{-2} \cL_c(\tilde{a}+\varepsilon^{-2}\sigma \tilde{W}_c) + \cF_c(\tilde{a} +\varepsilon^{-2}\sigma\tilde{W_c}  ). \]
Multiplying by $\tilde{a}$ we get for a constant $C>0$ that
\begin{align*}
    \frac{1}{2}\partial_T \|\tilde{a}\|^2&=\nu \varepsilon^{-2} \langle \cL_c( \tilde{a} +\varepsilon^{-2}\sigma \tilde{W}_c),\tilde{a}\rangle + \langle \cF_c (\tilde{a}+\varepsilon^{-2}\sigma\tilde{W}_c), \tilde{a}\rangle\\
    & \leq C \|\tilde{a}(T)\|^2 + C \| \tilde{W}_c(T)\| \|\tilde{a}(T) \| +C\|\tilde{W}_c(T)\|^4 - C \|\tilde{a}(T)\|^4\\
    & \leq C \| \tilde{a}(T)  \|^2 + C \| \tilde{W}_c(T)\|^2 + \| \tilde{W}_c(T)  \|^4 - C \| \tilde{a}(T)\|^4.
\end{align*}
Gronwall's inequality yields for two arbitrary constants $c,C>0$ that
\[\|\tilde{a}(T)\|^2 \leq c\|\tilde{a}(0)\|^2 + C\int_0^T e^{c(T-S)} [ \|\tilde{ W}_c(S)\|^2 +  \tilde{W}_c(\textcolor{black}{S})\|^4 ] ~\txtd S, \]
Thus  
\[\sup_{[0,T_0]}\|a(T)\|^2 \leq  C\sup_{[0,T_0]}\|\tilde{W}_c(T)\|^2 + c\|\tilde{a}(0)\|^2 + C\int_0^{T_0} e^{c(T-S)} [ \|\tilde{ W}_c(S)\|^2 +  \|\tilde{W}_c(S)\|^4 ] ~\txtd S, \]

proving the statement as the Wiener process has all moments of order one.
\end{proof}

\begin{theorem}\label{thm:approximation} 
Under the assumptions of Theorem \ref{thm:us_uc}, if the $\cN$-valued process $a$ solves the amplitude equation~\eqref{e:AE} with initial condition such that $\|a(0)\|=\cO(1)$ and $\|U_c(0)-a(0)\| =\cO(\varepsilon)$, then 
\begin{align}\label{approx}
\sup\limits_{T\in[0,T_0]}\| U_c(T)- a(T)\| = \cO(\varepsilon^{1-})\end{align}
for $\varepsilon\in (0,\varepsilon_0]$.
\end{theorem}
\begin{proof}

{\bf 1. Step. Effective dynamics of $U_c$.} Here we remove the term $B_c(U_c,U_s)$ from \eqref{Uc} to get a closed equation for $U_c$. In particular, we first observe that 
\[ \txtd U_c = \nu\varepsilon^{-2} \cL_c U_c + 2 B_c(U_c,U_s) + \varepsilon B_c(U_s,U_s) + F_c(U_c)]\txtd T + \sigma\varepsilon^{-2} \txtd \tilde{W_c}(T) +  R_F(T)\txtd T, \]
where $\sup_{[0,T_0]}\|R_F(T)\|_X=\cO(\varepsilon^{1-})$.
Here we  used that 
\[ 
\| F_c(U) -F_c(U_c) \| 
\leq C[\varepsilon \|U_c\|^2\|U_s\|_X +\varepsilon^2 \|U_c\| 
\|U_s\|_X^2 + \varepsilon^3 \|U_s\|_X^3]. 
\]
and 
\[ \nu\varepsilon^{-1} \| \cL_c U_s \|_Y \leq  C \varepsilon\|U_s\|_X.
\]

We rigorously remove now $B_c(U_c,U_s)$. To this aim, we apply It\^o's formula to $B_c(U_c, A^{-1}_sU_s)$. Since $B_c$ is bilinear, this results in
\[ \txtd B_c(U_c, A^{-1}_sU_s) = B_c(\txtd U_c, A^{-1}_s U_s) + B_c(U_c, A^{-1}_s\txtd U_s), \]
where the mixed term cancels since $\tilde{W}_c$ and $\tilde{W}_s$ are independent. The leading order term is given by 
\[ \cO(\varepsilon^{0-}) = B_c (U_c, A^{-1}_s U_s) \Big|_0^T = 
\varepsilon^{-2}  \int_0^T B_c(U_c,U_s)\txtd T + \varepsilon^{-2} \int_0^T B_c(U_c, A^{-1}_s B_s(U_c,U_c) )\txtd T + \cO(\varepsilon^{-1-}). 
\]
In conclusion, one can show that 
\[ \int_0^T B_c(U_c,U_s)\txtd S = \int_0^T \cG(U_c)\txtd S  + R(T),  \]
where the remainder $\sup_{[0,T_0]}\|R\|=\cO(\varepsilon^{1-})$, due to the assumptions on the nonlinear terms. 
The stochastic integrals $\int_0^T B_c(\txtd \tilde{W}_c, A^{-1}_sU_s)$ and $\int_0^T B_c(U_c, A^{-1}_s\txtd \tilde{W}_s)$  are of order $\cO(\varepsilon^{0-})$ and $\cO(1)$,
by the Burkholder-Davis-Gundy inequality and Assumption \ref{n}. In particular, for the Wiener process $A^{-1}_s\tilde{W}_s$
in $X$, we have for $k\geq 0$
\[ \sup_{[0,T_0]} \Big\|\int_0^T \cO(\varepsilon^k) \txtd A_s^{-1}\tilde{W}_s \Big\| = \cO(\varepsilon^k).
\]  
We refer to \cite[Lemma 3.6]{BB:26} for more details. \\

{\bf Step 2. Comparison with the amplitude equation.}\\
Setting \begin{align}\label{h}H(a): =\nu \varepsilon^{-2} \cL_c(a) + 2\cG(a) + F_c(a)
= \nu\varepsilon^{-2} \cL_c(a) + \cF_c(a)
\end{align}
where using \eqref{sign2} we have $\langle x-y,H(x)-H(y)\rangle \leq C\|x-y\|^2$ for all $x,y\in\cN$.

We know that
\[ \txtd a =H(a) \txtd T + \sigma\varepsilon^{-2} \txtd \tilde{W}_c(T) \]
and 
\[ \txtd U_c = H(U_c) \txtd T +  \sigma\varepsilon^{-2}\txtd \tilde{W}_c(T) + \txtd R, \]
where $\sup_{T\in[0,T_0]} \|R(T)\| =\cO(\varepsilon^{1-})$. Taking the difference, the noise cancels and we get 
\[ \txtd (a-U_c) = [H(a) - H(U_c)] \txtd T - \txtd R . \]
Denoting $h:=a-U_c+R$ we get the energy estimate
\begin{align*}
\frac{1}{2}\frac{\txtd}{\txtd T} \|h\|^2 
&\leq \langle h , H(a) - H(U_c) \rangle 
=  \langle a - U_c , H(a) - H(U_c) \rangle +  \langle R , H(a) - H(U_c) \rangle \\
&\leq C\|a-U_c\|^2+ C\|R\| \|a-U_c\| (\|a\|^2+\|U_c\|^2)\\
&\leq C\|h\|^2+ C\|R\|^2(1+\|a\|^4+\|U_c\|^4).
\end{align*}
Since $\sup_{[0,T_0]}\|a\|=\cO(1)$, $\sup_{[0,T_0]}\|U_c\|=\cO(1)$ and $\sup_{[0,T_0]}\|R\|=\cO(\varepsilon^{1-})$, Gronwall's inequality entails
\[ 
\sup_{[0,T_0]}\|U_c(T) - a(T) \|^2 
\leq 2\sup_{[0,T_0]}\|h (T)\|^2 +\cO(\varepsilon^{2-})
\leq \cO(\varepsilon^{2-}).
\]
\end{proof}



\subsection{Finite-time Lyapunov exponents}\label{sec:ftle}

We consider the linearization of \eqref{spde} along an arbitrary solution $u$ given by 
\begin{equation}\label{linearization}
\begin{cases}
    \partial_t v = \cA v + \nu \cL v + 2B(u,v) + DF(u) v\\
    v_0=v(0).
    \end{cases}
\end{equation}
On the slow-time $v(t)=\varepsilon V(t\varepsilon^2)$ and $u=\varepsilon U(t\varepsilon^2)$ this reads as 
\begin{equation}\label{e:linearization}
\begin{cases}
    \partial_t V =  \varepsilon^{-2}\mathcal{A} V + \varepsilon^{-2}\nu \mathcal{L} V + 2\varepsilon^{-1}B(U,V) + DF(U) V \\
    V_0=V(0).
    \end{cases}
\end{equation}

For $t>0$ we denote the random solution operator $\cU_{u_0}(t):X\to X$ such that $v(t)=\cU_{u_0}(t)v_0$, where $v$ is a solution of \eqref{linearization} given the initial condition $v_0\in X$.

\begin{definition}{\em (Finite-time Lyapunov exponent)}. Let $t>0$ be fixed. We call a finite-time Lyapunov exponent for a solution $u$ of the SPDE \eqref{spde} with initial condition $u_0$ 
\begin{align}\label{ftle}
    \lambda_t(u_0):=\lambda(t,\omega,u_0) &=\frac{1}{t} \ln \left( \| \cU_{u_0}(t) \|_{\cL(X)}\right) \nonumber \\
    & = \frac{1}{t} \ln \left(\sup\{ \|v(t)\| / \|v(0)\| \ : \  v \text{ solves \eqref{linearization} with }v(0)\not=0 \}\right) \nonumber \\
&= \frac{1}{t} \ln \left(\sup\{ \|v(t)\|  \ : \  v \text{ solves \eqref{linearization} with }\|v(0)\|=1 \}\right).
\end{align}
\end{definition}


\begin{remark} Let us remark.
\begin{itemize} 
    \item If the flow corresponding to \eqref{spde} is Fr\'echet differentiable, then this reduces to the original definition of FTLEs given in~\cite{BEN:23}. Here we simply define the FTLEs as the solution of the linearization \eqref{e:linearization}.
    \item The Fr\'echet differentiability of the flow follows subtracting the stochastic convolution and applying the pathwise deterministic results for example in \cite{Henry81} to the PDE with random non-autonomous coefficients. 
\end{itemize}
\end{remark}

\section{Approximation Result}\label{sec:3}

We recall the linearization
\begin{equation*}\label{linearization:v}
\begin{cases}
    \partial_T V =  \varepsilon^{-2}\mathcal{A} V + \varepsilon^{-2}\nu \mathcal{L} V + 2\varepsilon^{-1}B(U,V) + \txtD F(U) V \\
    V_0=V(0).
    \end{cases}
\end{equation*}
Since $B_c(\cdot,\cdot)=0$ on $\cN$, the ansatz $U=U_c+\varepsilon U_s$ and $V=V_c+V_s$ leads to the following linear equations for $V_c$ 
\begin{align}\label{Vc}
\partial_T V_c &= \nu\varepsilon^{-2} \cL_c V_c +\nu\varepsilon^{-2} \cL_c V_s + 2\varepsilon^{-1} B_c(U_c,V_s) +2 B_c(U_s,V_c) +2 B_c(U_s,V_s)\\
& + P_c D F(U_c+\varepsilon U_s) (V_c+V_s) \nonumber
\end{align}
and $V_s$, respectively
\begin{align}\label{V_s}
\partial_T V_s 
& = \varepsilon^{-2} \cA_s V_s + \nu \varepsilon^{-2} \cL_s V + 2\varepsilon^{-1} B_s(U,V) + P_s DF(U) (V)\nonumber \\
 & = \varepsilon^{-2} \cA_s V_s + \nu \varepsilon^{-2} \cL_s V_c + \nu \varepsilon^{-2} \cL_s V_s\\
& \quad + 2\varepsilon^{-1} B_s(U_c,V_c) + 2\varepsilon^{-1}B_s(U_c,V_s) + 2B_s(U_s,V_c) +2B_s(U_s,V_s) \nonumber \\
& \quad + P_s DF(U_c+\varepsilon U_s) (V_c+V_s).\nonumber
\end{align}

We first state a result established in \cite[Theorem 4.4]{BB:26}.
\begin{theorem}\label{thm:lyapappr}
Let $U$ be the solution of the SPDE \eqref{e:SPDE} on the slow time-scale $T$ and let $a$ be a given solution of the AE~\eqref{e:AE}. 
We denote by $V$ the linearization around $U$ and $\varphi$ the linearization of the amplitude equation~\eqref{e:AE} around $a$ such that  $\varphi(0)=P_cV(0).$  
We denote by $\lambda^U_T$ the FTLE of the SPDE and by $\lambda^a_T$ the FTLE of the AE. 
We further denote 
\[K_X(T):=\sup\limits_{\|V(0)\|=1}\|V(T)-\varphi(T)\| 
\quad\text{and}\quad
K_\cN(T):= \sup\limits_{\|V(0)\|=1, V(0)\in\cN} \|V(T)-\varphi(T)\|. 
\]
Then 
\[
 -\frac{2}{T} C K_\cN(T) e^{-T\lambda^a_T} \leq 
\lambda^U_T - \lambda^a_T \leq   \frac{1}{T} K_X(T)e^{-T\lambda^a_T},  
\]
where the lower bound only holds if $K_\cN(T) e^{-T\lambda^a_T}\leq 1/2$.
\end{theorem}

Our main problem here is that we cannot rely on a stable cubic in the equation for $V$, thus we are only able to show logarithmic moments of $V$, alternatively, we could try to verify bounds on exponential moments for $U$, in order to obtain moments also for $V$.

\begin{theorem}\label{o:v}
Under the Assumptions of  Theorem \ref{thm:approximation} we have
    \[
\sup_{\|V(0)\|=1}\sup_{T\in[0,T_0]}\|V(T)\|
=  \cO_{\log}(1).\]
\end{theorem}

\begin{proof}
   The proof is based on energy estimates. Taking the inner product with $V$ in \eqref{linearization:v} we get 
   \begin{align*}
       \frac{1}{2}\frac{\txtd }{\txtd T} \|V\|^2_X &\leq -\frac{c_A}{\varepsilon^2} \|V_s\|^2_{Y^*} + C \varepsilon^{-2}\nu \|V\|^2 + 2\varepsilon^{-1} \langle B(U,V),V \rangle_{Y,Y^*} + \langle \txtD F(U)V,V \rangle
   \end{align*}
where we used the dissipativity of the cubic \eqref{e:stableF} to drop the last term. 

For the term involving $B$ we use that $B_c$ vanishes on $\cN$ together with the $\varepsilon$-Young inequality, as in the proof of Theorem \ref{thm:mom:u} to obtain 
\begin{align*}
\varepsilon^{-1} \langle B(U,V),V \rangle_{Y,Y^*}
&= \varepsilon^{-1} \langle B(U,V),V_s \rangle_{Y,Y^*} + \varepsilon^{-1} \langle B_c(U,V_s),V_c \rangle_{Y,Y^*} 
+ \langle B_c(U_s,V_c),V_c \rangle_{Y,Y^*}\\
&\leq C\varepsilon^{-1} \|U\| \|V\| \|V_s\|_{Y^*} 
+ C\varepsilon^{-1} \|V_s\| \|U\| \|V_c\|
+C\|U_s\| \|V\| \|V_c\|  \\ 
& \leq \frac{c_A}{4\varepsilon^2} \|V_s\|^2_{Y^*} 
+ C ( \|U_c\|^2 + \|U_s\|^2 )\|V\|^2  
\end{align*}
We get in total that
\[ \frac{1}{2}\frac{\txtd}{\txtd T}\| V(T) \|^2_X \leq C( 1+ \|U_c\|^2_X  +\|U_s\|^2_X ) \|V\|^2_X.
\]
Gronwall's inequality entails
\[ \|V(T)\|^2_X \leq \|V_0\|^2  \exp \Big(C\int_0^T( 1+\|U_c(S)\|^2_X  +  \|U_s(S)\|^2_X ) \txtd S \Big). \]
This combined with the bounds on $\sup_{[0,T_0]}\|U_c(T)\|=\cO(1)$ and $\int_0^{T_0}\| U_s(T)\|^2 \txtd T =\cO(1)$ established in Theorem \ref{thm:us_uc} proves  that 
\[ \sup\limits_{\| V(0)\|=1}\sup\limits_{T\in[0,T_0]}\|V(T)\|=\cO_{\log}(1). \]

\end{proof}

\begin{theorem} \label{thm:linear}
   Let $a$ be a solution of the AE~\eqref{e:AE}, $u$ be a solution of the SPDE~\eqref{spde} such that $\| U_c(0) -a(0)\|\leq c\varepsilon$.
   Then 
   \[
\sup_{\|V(0)\|=1}\sup_{T\in [0,T_0]}\|V_s(T) - e^{T\varepsilon^{-2}\cA_s}V_s(0)\|
= \varepsilon \cO_{\log}(1)\]
 and  
\[\|V_s(T)\| = e^{-cT\varepsilon^{-2}}\cO(1) + \varepsilon \cO_{\log}(1)\]
\[
\sup_{\|V_0\|=1, T\in[0,T_0]} \| V_c(T) -\varphi(T) \| = \varepsilon^{1-}\cO_{\log}(1), \] where $\varphi$ is the linearization of the AE~\eqref{e:AE} around a solution $a$ satisfying the equation
 \[
\txtd \varphi = 
[\nu\varepsilon^{-2} \cL_c \varphi + D\cF_c(a) \varphi ]~\txtd T.
\]
\end{theorem}

As a consequence, we easily derive the following bounds for $K_X$ and $K_{\cN}$
\begin{corollary}
   Under the assumptions of Theorem \ref{thm:linear} we have
   \begin{align}\label{KN:KX}
       K_X(T) =(e^{-cT/\varepsilon^2} +\varepsilon^{1-} )\cO_{\log}(1), \quad K_{\cN}(T) =(\varepsilon^{1-})\cO_{\log}(1).
   \end{align}
\end{corollary}
\begin{proof}
This immediately follows from  Theorem \ref{thm:linear} since 
\begin{align*}
    K_X(T)= \sup\limits_{\|V_0\|_X=1} \|V(T)-\varphi(T)\|_X \leq  \sup\limits_{\|V_0\|_X=1} (\|V_s(T)\|_X + \|V_c(T) - \varphi(T)\|_X).
\end{align*}
\end{proof}

\begin{proof}(of Theorem \ref{thm:linear})
{\bf Step 1. Estimate on $V_s$.}\\
This is similar to the first step of Theorem \ref{thm:approximation}. The mild solution is given by
\begin{align*}
    V_s(T) = e^{\varepsilon^{-2} T \cA_s} V_s(0) + \int_0^T e^{\varepsilon^{-2} (T-S)\cA_s} \cR(S) \txtd S,
\end{align*}
where $\cR$ collects all the other terms in the equation for $V_s$.
\[
\cR= \nu \varepsilon^{-2} \cL_s V_c + \nu \varepsilon^{-2} \cL_s V_s
 + 2\varepsilon^{-1} B_s(U_c,V) + 2B_s(U_s,V) 
+ P_s DF(U)V.
\]
Now
\begin{align*}
   \| V_s(T) - e^{\varepsilon^{-2} T \cA_s} V_s(0)  \|_X 
   & \leq \int_0^T \|e^{\varepsilon^{-2} (T-S)\cA_s} \|_{\cL(Y,X)} \txtd S
   \sup_{\|V(0)\|=1}\sup_{[0,T_0]}\|\cR\|_Y\\
   &=C\varepsilon^2 \sup_{\|V(0)\|=1}\sup_{[0,T_0]}\|\cR(T)\|_Y
\end{align*}
 We now use the bounds on $U_c=\cO(1)$, $U_s=\cO(\varepsilon^{0-})$, and $U=\cO(1)$ in Theorem \ref{thm:approximation} and the fact that $V=\cO_{\log}(1)$ by Theorem \ref{o:v} . 

 We omitt the details here, as it is straightforward to check all terms. 

{\bf{Step 2. The It\^o trick.}}\\
In order to emphasize the terms containing $B_s(U_c,U_c)$ respectively $B_s(U_c,V_c)$, 
we write \[ \txtd U_c =f_c \txtd T +\sigma\varepsilon^{-2}\txtd \tilde{W_c} \]
and
\[ \txtd U_s = [\varepsilon^{-2} \cA_s U_s  + \varepsilon^{-2} B_s(U_c,U_c) +f_s  ]\txtd T +\sigma\varepsilon^{-3}\txtd\tilde{W}_s, \]
where 
\[ f_c = \nu \varepsilon^{-2} \cL_c U_c + \nu \varepsilon^{-1} \cL_c U_s + 2 B_c(U_c,U_s) + \varepsilon B_c(U_s,U_s) + F_c(U_c +\varepsilon U_s) \]
with
\[
\sup_{T\in [0,T_0]}\|f_c(T)\| = \cO(\varepsilon^{0-})  
\]
and 
\[ f_s =2 \varepsilon^{-1} B_s(U_c,U_s)  +B_s(U_s,U_s) + \varepsilon^{-3}\nu \cL_s U_c + \nu\varepsilon^{-2}\cL_s U_s + \varepsilon^{-1} F_s(U_c+\varepsilon U_s). \]
with
\[
\sup_{T\in[0,T_0]}\|f_s(T)\|_Y = \cO(\varepsilon^{-1-}). 
\]
Furthermore, we write for the two linearizations
\[ \txtd V_c =g_c \txtd T, \] where $g_c$ is the right-hand-side of equation \eqref{Vc} 
with
\[
\sup_{\|V(0)\|=1}\sup_{[0,T_0]}\|g_c\| = \varepsilon^{-1}  \cO_{\log}(1) 
\]
and
\[ \txtd V_s =  [ \varepsilon^{-2}\cA_s V_s + 2\varepsilon^{-1} B_s(U_c,V_c) + g_s ] \txtd T, \]
where 
\[ g_s =\nu \varepsilon^{-2}\cL_s V_c +\nu\varepsilon^{-2} \cL_s V_s + 2\varepsilon^{-1} B_s(U_c,V_s) + 2B_s(U_s,V_c) + 2B_s(U_s,V_s) +P_s DF(U_c+\varepsilon U_s)(V_c+V_s).  
\]
with
\[
\sup_{\|V(0)\|=1}\sup_{T\in[0,T_0]}\|g_s(T)\| = \varepsilon^{-1}  \cO_{\log}(1). 
\]
We first apply It\^o's formula to the bilinear map
\[ \Psi_1:=B_c(U_c, \cA^{-1}_s V_s)  \] which gives
\[ \txtd \Psi_1 = B_c(\txtd U_c, \cA^{-1}_s V_s) +B_c(U_c,\cA^{-1}_s \txtd V_s). \]
Plugging the terms in leads to
\begin{align*}
    \txtd \Psi_1 &= \varepsilon^{-2}B_c(U_c,V_s) \txtd T + 2\varepsilon^{-1}B_c(U_c, \cA^{-1}_s B_s(U_c,V_c)) \txtd T\\& + B_c(f_c, \cA^{-1}_s V_s)\txtd T + B_c(U_c, \cA^{-1}_s g_s)\txtd T
    + \sigma \varepsilon^{-2}B_c(\txtd \tilde{W}_c, \cA^{-1}_s V_s ).
\end{align*}
Multiplying with $2\varepsilon$ and integrating, we obtain
\begin{align*}
    2 \varepsilon^{-1} \int_0^T B_c(U_c,V_s)\txtd S &= -4 \int_0^T B_c(U_c, \cA^{-1}_s B_s(U_c,V_c)) \txtd S
    + R_1(T),
\end{align*}
where 
\begin{align*}
    R_1(T) & = 2 \varepsilon (\Psi_1(T) -\Psi_1(0)) -2 \varepsilon \int_0^T B_c( f_c, \cA^{-1}_s V_s ) \txtd S - 2\varepsilon \int_0^T B_c(U_c, \cA^{-1}_s g_s ) \txtd S\\
    & - 2\varepsilon^{-1}\sigma \int_0^T B_c( \txtd \tilde{W}_c, \cA^{-1}_s V_s )\txtd S.
\end{align*}
with 
\[
\sup_{\|V(0)\|=1}\sup_{T\in[0,T_0]}\|R_1(T)\| = \varepsilon^{1-}\cO_{\log}(1).
\]

To bound the stochastic integral, one uses the  Burkholder-Davis-Gundy inequality \cite{MR:16} for the function $f(x)=\log (1+x)$ which leads to
\begin{align}\label{bdg:log} \E \log (1+ \sup\limits_{0\leq S\leq T } \|M_S\| ) \leq C \E[\log ( 1+ \sqrt{\langle M_T\rangle})]. 
\end{align}
We remark that this version of the BDG inequality is suitable for our aims, since it does not involve the existence of $L^p$ moments for $V$.
In particular, the quadratic variation of the integral 
\[  \Big\langle \int_0^\cdot B_c( \txtd \tilde{W}_c, \cA^{-1}_s V_s )\txtd S \Big\rangle_T \leq C \text{tr}(Q_c) \int_0^T \|V_s(S)\|^2 \txtd S. \]

Secondly, we apply It\^o's formula to 
\[ \Psi_2:=B_c(V_c, \cA^{-1}_s U_s) \]
to get 
\[ \txtd \Psi_2 =B_c( \txtd V_c, \cA^{-1}_sU_s ) + B_c(V_c, \cA^{-1}_s \txtd U_s  ).  \]
Plugging in the equations for $V_c$ and $U_s$ leads to
\begin{align*}
    \txtd \Psi_2 &= \varepsilon^{-2} B_c(V_c, U_s) \txtd T +\varepsilon^{-2} B_c( V_c, \cA^{-1}_s B_s(U_c,U_C) ) \txtd T + B_c(g_c, \cA^{-1}_s U_s )\txtd T + B_c(V_c, \cA^{-1}_sf_s)\txtd T\\
    & + \sigma\varepsilon^{-3} B_c(V_c, \cA^{-1}_s \txtd \tilde{W}_s).
\end{align*}
Multiplying by $2\varepsilon^2$ entails
\begin{align*}
    2 \int_0^T B_c(U_s, V_c) \txtd S = -2 \int_0^T B_c(V_c,  \cA^{-1}_s B_s(U_c,U_c) )\txtd S + R_2(T),
\end{align*}
where 
\begin{align*}
    R_2(T) &= 2\varepsilon^2 (\Psi_2(T) -\Psi_2(0)) - 2\varepsilon^2 \int_0^T B_c( g_c, \cA^{-1}_sU_s )\txtd S - 2\varepsilon^2 \int_0^T B_c(V_c, \cA^{-1}_s f_s) \txtd S\\
    & + 2\sigma \varepsilon^{-1} \int_0^T B_c(V_c, \cA^{-1}_s\txtd \tilde{W}_s ).
\end{align*}
with
\[
\sup_{\|V(0)\|=1}\sup_{T\in[0,T_0]}\|R_2(T)\| = \varepsilon^{1-}  \cO_{\log}(1). 
\]
To bound the stochastic integral, we use \eqref{bdg:log} together with the following quadratic variation of the stochastic integral
\[ \Big\langle  \int_0^\cdot B_c(V_c, \cA^{-1}_s\txtd \tilde{W}_s ) \Big\rangle_T \leq C \|\cA^{-1}_s Q^{1/2}_s\|^2_{\cL_2(X)} \int_0^T \| V_c(S)\|^2\txtd S.  \]
Since \[ D\cG(a) h = - B_c(h, \cA^{-1}_s B_s(a,a) ) - 2B_c (a, \cA^{-1}_s B_s(a,h) ), \]
this further results in 
\begin{align}\label{replace:vc}
    2\varepsilon^{-1} \int_0^T B_c(U_c,V_s)\txtd S + 2\int_0^T B_c(U_s,V_c) \txtd S 
    & = 2\int_0^T D\cG(U_c) V_c \txtd S + R_1(T) +R_2(T).
\end{align}
{\bf Step 3. Effective dynamics of $V_c$.} 
Plugging in \eqref{replace:vc} in \eqref{Vc} and integrating we obtain
\begin{align*}
    V_c(T) = V_c(0) + \int_0^T [ \nu \varepsilon^{-2} \cL_c V_c + 2 D\cG(U_c) V_c + D F_c(U_c) V_c ] \txtd S + R_V(T),
\end{align*}
where
\begin{align*}
    R_V(T) &= R_1(T) + R_2(T) +\nu\varepsilon^{-2} \int_0^T \cL_c V_s \txtd S + 2 \int_0^T B_c(U_s,V_s)\txtd S\\
    & + \int_0^T[ P_c D F(U_c+\varepsilon U_s) (V_c+V_s) - P_c DF (U_c) V_c]\txtd S.
\end{align*}
Since $F$ is cubic, $DF$ is quadratic and therefore locally Lipschitz continuous. Based on this, one can easily infer that
\[ \sup\limits_{T\in[0,T_0]} \|R_V(T)\| = \varepsilon^{1-}\cO_{\log}(1) . \]
{\bf Step 4. Comparison with the amplitude equation.} Setting
\[e:=V_c-\varphi - R_V 
\]
we get, recalling the definition of $H$ from \eqref{h} and the equalities 
\[
\partial_T V_c = DH(U_c)V_c +\partial_T R_V
\quad \text{and}\quad 
\partial_T \varphi = DH(a)\varphi
\]
the equation 
\[
    \partial_T e 
     = DH (a)(e+R_V) + [DH (V_c) - DH(a)] V_c
\]
By the stability of $\cF_c$ contained in $H$,
we have $\langle DH(a)e,e\rangle \leq C|e|^2$ and thus 
\begin{align*}
\frac12 \partial_T \|e\|^2
   & = \langle DH (a) e, e\rangle 
    + \langle DH (a)R_V+ [DH (V_c) - DH(a)] V_c, e\rangle \\
    &\leq C\|e\|^2 +  C (\|DH (a)R_V \|^2 + \|[DH (V_c) - DH(a)]\| ) \|V_c\|^2 \\
     &\leq C\|e\|^2 
     +  \varepsilon^{2-}\cO_{\log}(1).
\end{align*}
Gronwall's inequality proves the claim.
\end{proof}


\section{Approximation of invariant measures}\label{sec:four}




In this section we approximate invariant measures of SPDEs with invariant measures of AE. To this aim we introduce the following definitions.

\begin{definition}\label{def:w}
    Let $q\geq 1$ and consider two probability measures $\mu_1,\mu_2$ on a separable Hilbert space $E$ having finite moments of order $q$. We introduce the
    \begin{itemize}
        \item $q$-Wasserstein distance 
        \[ \cW_q(\mu_1,\mu_2)  :=\inf_{\pi \in \Pi(\mu_1,\mu_2)} \Big(\int_{E\times E} \| x-y\|^q_X \Pi(\txtd x, \txtd y ) \Big)^{1/q}.\]
        \item truncated Wasserstein distance 
          \[ \cW_{\mathrm{tr}}(\mu_1,\mu_2)  :=\inf_{\pi \in \Pi(\mu_1,\mu_2)} \int_{E\times E} 1 \wedge \| x-y\|_X \Pi(\txtd x, \txtd y ).\]
    \end{itemize}
\end{definition}
The distance $\cW_{\mathrm{tr}}$ metrizes the weak convergence on the space of probability measures on $X$ and 
\[\cW_{\mathrm{tr}}(\mu_1,\mu_2) \leq \cW_q(\mu_1,\mu_2) ,\]
whenever the latter is finite.\\


We now assume that the SPDE \eqref{e:SPDE} on the slow scale has a stationary solution with initial condition $U(0)=U^*$ with law $\mu^U$. 




The next result is an improvement of Theorem \ref{thm:mom:u} because now we start in the invariant measure of the SPDE and not with an initial condition which is $\cO(1)$ and show that the solution of the SPDE remains of order $\cO(1)$.

\begin{theorem}[Moments and concentration of invariant measures]\label{attractivity}

Let $\mu^U$ be an invariant measure of the SPDE 
 \eqref{e:SPDE} on the slow time scale.~Then for $q\geq 1$, this measure satisfies 
\begin{align*} &\sup\limits_{\varepsilon\leq \varepsilon_0} \int_X \| u\|^q_X \mu^U(\txtd u)<\infty,
\\
& \int_X \|P_s u\|^q_X \mu^U(\txtd u)\leq C \varepsilon^q
\end{align*}
and for all $p\in(0,1)$ there exists a constant $C_p$ independent of $\varepsilon$ such that
\begin{align}\label{concentration} \mu^U( \{ u: \|P_c u \| \leq C_p, \|P_s u\| \leq C_p \varepsilon \})>p 
\end{align}
and for all $q\geq1$
\begin{align}\label{wasserstein} \cW_q (\mu^U, (P_c)_*\mu^U )\leq C \varepsilon, \end{align}
where $\cW_q$ is the Wasserstein $q$-distance introduced above and $(P_c)_*\mu^U$ denotes the pushforward measure of $\mu^U$ under $P_c$.
\end{theorem}


\begin{proof}       

We start the SPDE with an initial data $U^*$  which is distributed according to $\mu^U$, i.e. $\text{Law}(U^*)=\mu^U$. By invariance, the law of $U(T_0)$ (for any $T_0>0$) is $\mu^U$, which means that
\[ 
\E \|U^*\|^q_X =
\int_X \|u\|^q_X\mu^U(\txtd u) <\infty,
\]
as established in Theorem \ref{thm:mom:u}.
We now focus on a moment bound for the stable component $U_s$. To this aim, we use the variation of constants formula for $T_0>0$
\begin{align}
    P_sU(T_0)
    &= e^{\varepsilon^{-2} T_0 \cA_s }P_sU(0) +\nu \varepsilon^{-2} \int_0^{T_0} e^{\varepsilon^{-2} (T_0-S)\cA_s } \cL_s (U(S))\txtd S + \varepsilon^{-1}\int_0^{T_0} e^{\varepsilon^{-2}(T_0-S) \cA_s }B_s(U(S))\txtd S \nonumber \\
    & +\int_0^{T_0} e^{\varepsilon^{-2}(T_0-S) \cA_s } F_s(U(S)) \txtd S + \sigma \varepsilon^{-2} \int_0^{T_0} e^{\varepsilon^{-2} (T_0-S)\cA_s }\txtd W_s(S) \label{mild:sol:m}
\end{align}
and estimate each term in $L^q(\Omega;X)$ as follows.
For the initial datum, we have
\[ \|e^{\varepsilon^{-2} T_0 \cA_s  } P_sU(0)\|_{L^q(\Omega;X)} \leq C e^{-\mu \varepsilon^{-2}T_0} \|U^*\|_{L^q(\Omega;X)}. \]
For the second term we use that $\nu\varepsilon^{-2}=\cO(1)$ and Minkowski's inequality to bound
\begin{align*}
\Big\| \int_0^{T_0} e^{\varepsilon^{-2} (T_0-S)\cA_s } \cL_s U(S)\txtd S  \Big\|_{L^q(\Omega;X)} 
&\leq C \int_0^{T_0} \| e^{\varepsilon^{-2} (T_0-S)\cA_s } \|_{\cL(Y,X)} \|\cL_s U(S)\|_{L^q(\Omega;Y)} \txtd S  \\
&\leq C \int_0^{T_0} \| e^{\varepsilon^{-2} (T_0-S)\cA_s } \|_{\cL(Y,X)}  \txtd S \cdot \|U^*\|_{L^q(\Omega;Y)} \\
&\leq C_q \varepsilon^2 ,
\end{align*}
where we get $\varepsilon^2$ from the convolution and bound the moments of $U$ due to Theorem \eqref{thm:mom:u}.
For the quadratic nonlinearity, we obtain
\begin{align*}
    \Big\| \int_0^{T_0} e^{\varepsilon^{-2} (T_0-S)\cA_s } B_s(U(S))\txtd S  \Big\|_{L^q(\Omega;X)}& \leq C \int_0^{T_0} \| e^{\varepsilon^{-2} (T_0-S)\cA_s } \|_{\cL(Y,X)} \|B_s(U(S))\|_{L^q(\Omega;Y)} \txtd S\\
    & \leq C \varepsilon^2  \|U^*\|^2_{L^{2q}(\Omega;X)},
\end{align*}
which is finite again by Theorem \eqref{thm:mom:u}.
For the cubic term we use that
\[ \| F_s(U(S))\|_{L^q(\Omega;Y)} \leq C (1+ \|U^*\|^3_{L^{3q}(\Omega;X) }). \]
We thus obtain a similar bound of $\cO(\varepsilon^2)$ for the term above.
For the stochastic term we use that $\sigma\varepsilon^{-2}=\cO(1)$ and that
\[ \sigma \varepsilon^{-2} \int_0^{T_0} e^{\varepsilon^{-2}(T_0-S)\cA_s }\txtd W_s(S) \stackrel{\text{law}}= \varepsilon \sigma \varepsilon^{-2} \int_0^{T_0 \varepsilon^{-2} } e^{r\cA_s} \txtd \tilde{W}_s(r),  \]
where $\tilde{W}$ is a rescaled Brownian motion. Since the stochastic integral has moments of order $q$ for all times, we
conclude that the last term of \eqref{mild:sol:m} is of order $\cO(\varepsilon)$. Putting these together, we infer that 
\begin{align*} 
\|P_sU^*\|_{L^q(\Omega;X)} =
\|P_sU(T_0)\|_{L^q(\Omega;X)} \leq e^{-\mu\varepsilon^{-2}T_0 }\|P_sU^*\|_{L^q(\Omega;X)}  + C \varepsilon. 
\end{align*}
Choosing $T_0$ large enough, such that $e^{-\mu\varepsilon^{-2}T_0 }<1/2$, we get that 
\begin{align}\label{stable:moments} \|P_sU^*\|_{L^q(\Omega;X)} \leq C_q \varepsilon.
\end{align}
Since $U^*$ is distributed according to $\mu^U$, this means that
\[ \int_X \|P_s u\|^q_X \mu^U(\txtd u) \leq C_q \varepsilon^q, \]
as stated. Moreover, by Theorem \ref{thm:mom:u} and \eqref{stable:moments} and Markov's inequality we get \eqref{concentration}. Finally, \eqref{wasserstein} follows by \eqref{stable:moments} by using the canonical coupling between $U$ and $P_cU$. More precisely, defining the coupling between $\mu^U$ and $(P_c)_*\mu^U$ as
\[ \tilde{\Pi} :=(\text{Id}, P_c)_* \mu^U \]
we get 
\begin{align*}
    W^q_q ( \mu^U, (P_c)_*\mu^U ) &=\inf_{\Pi\in\Pi(\mu^U, (P_c)_*\mu^U) } \int_{X\times X} \| x-y \|^q_X \Pi(\txtd x, \txtd y)\\
    & \leq \int_{X\times X} \|x-y\|^q_X \tilde{\Pi}(\txtd x, \txtd y)\\
    & \leq \int_X \| u-P_cu\|^q_X \mu^U(\txtd u)\\
    & = \int_X \|P_s u\|^q_X \mu^U(\txtd u),
  \end{align*}
  which proves \eqref{wasserstein}.

\end{proof}

\begin{assumptions}\label{ass:m}
Let $\mu^a$ be the invariant measure of the AE, let $(P^a_T)_{T\geq 0} $ the Markov transition semigroup associated to the AE and denote by $(P^a_T)^*_{T\geq 0}$ its dual. We assume the following contracting property w.r.t.~to the $q$-Wasserstein distance, i.e.~that
there exists $T\in[0,T_0]$, $\delta\in(0,1)$ and $q>1$ such that 
\begin{align}
    \cW_q( (P^a_T)^* \cM,\mu^a ) \leq \delta \cW_q (\cM,\mu^a) \text{ for all measures } \cM \text{ on } \cN,  
\end{align}
having moments of order $q$. 


\end{assumptions}


\begin{remark}
     Such a contraction assumption with respect to the  truncated wasserstein distance follows from \cite{HMS:11}. For our setting, i.e.~a contraction with respect to the $q$-Wasserstein distance, we refer to \cite[Example 2.2]{W:20} and \cite{E:16}. For our arguments in the proof of Theorem \ref{thm:conv:w}, we do not need exponential convergence, any rate is sufficient. 
\end{remark}   


We now show that the invariant measure of the SPDE and the invariant measure of the AE are close to each other with respect to the Wasserstein distance. Here we identify measures on $\cN$ with the trivial extension to $X$.
 \begin{theorem}\label{thm:conv:w}
 Let $\mu^U$ be the invariant measure of the rescaled SPDE satisfying Theorem \ref{attractivity} and assume that Assumption \ref{ass:m} is satisfied. Then 
 \begin{align}\label{spde:a:mass}
     \cW_q ((P_c)_* \mu^U , \mu^a ) =\cO( \varepsilon^{1-})
  \quad\text{and}\quad
     \cW_q (\mu^U,\mu^a ) =\cO( \varepsilon^{1-}).
 \end{align}
 \end{theorem}
\begin{proof}
We set $\overline{\mu}:=(P_c)_* \mu^U $ and start the rescaled SPDE in $U_0$ which is distributed according to $\mu^U$
and the amplitude equation with $a(0)=P_cU_0$. 
Due to invariance, the law $\text{Law}(U(T)) =\mu^U$, $\text{Law}(U_c(T))=\overline{\mu}$ and $\text{Law}(a(T))=(P^a_T)^*\overline{\mu}$. Therefore, we have due to Theorem \ref{thm:approximation} that

\begin{align}\label{w:1}
    \cW_q ( \overline{\mu}, (P^a_T)^*\overline{\mu}  )&\leq \Big(\E \|U_c(T) - a (T) \|^q\Big)^{1/q} =\cO( \varepsilon^{1-}),
\end{align}
due to \eqref{approx}. Furthermore, by Assumption \ref{ass:m}
\begin{align*}
    \cW_q (\overline{\mu}, \mu^a ) &\leq \cW_q ( \overline{\mu}, (P^a_T)^*\overline{\mu}  ) + \cW_q ( (P^a_T)^*\overline{\mu},\mu^a)\\
    &= \cO(\varepsilon^{1-}) + \delta \cW_q(\overline{\mu},\mu^a).
\end{align*}
Thus $ \cW_q (\overline{\mu}, \mu^a )=\cO(\varepsilon^{1-})$ as $\delta\in(0,1)$. Due to~\eqref{wasserstein} we know that 
\begin{align*}
    \cW_q( \mu^U, \overline{\mu} )^q &\leq \int_X \| u- P_c u \|^q \mu^U (\txtd u)\\
    & = \int_X \|P_s u \|^q \mu^U(\txtd u) =\cO(\varepsilon^q).
\end{align*}
This further results in 
\begin{align*}
    \cW_q (\mu^U,  \mu^a)& \leq \cW_q(\mu^U,  \overline{\mu}) + \cW_q ( \overline{\mu},  \mu^a  )\\
    & =\cO(\varepsilon) + \cO( \varepsilon^{1-}) = \cO( \varepsilon^{1-}).
\end{align*}
\qed
\end{proof}

\section{Approximation of FTLEs}\label{sec:4}

We now establish an approximation result for the FTLEs of the SPDE starting in $\mu^U$ with the FTLEs of the AE starting in $\overline{\mu}$.



Recalling Subsection \ref{sec:ftle}, for \(u_0\in X\), let
\[
    \lambda_T^U(u_0)
    :=\frac1T\log\bigl\|\txtD_{u_0}\Phi_T^U(u_0)\bigr\|_{\mathcal L(X)}=\frac{1}{T}\log\bigl\|\cU_{u_0}(T)\bigr\|_{\mathcal L(X)}
\]
denote the finite-time Lyapunov exponent of the rescaled SPDE over the
time interval \([0,T]\). Similarly, for \(a_0\in\mathcal \cN\), let
\[
    \lambda_T^a(a_0)
    :=\frac1T\log\bigl\|\txtD_{a_0}\Phi_T^a(a_0)\bigr\|_{\mathcal L(\mathcal \cN)}=:\frac1T\log\bigl\|\cS^a_{a_0}(T) \bigr\|_{\mathcal L(\mathcal \cN)}
\]
denote the corresponding finite-time Lyapunov exponent of the amplitude
equation \eqref{e:AE}. Here \( \Phi_T^a(a_0) \) denotes the solution operator of the amplitude equation starting in $a_0\in\cN$ and we set $\txtD_{a_0}\Phi_T^a(a_0):=\cS^a_{a_0}(T)$. Both quantities $\lambda^U$ and $\lambda^a$ depend implicitly on the realization of the driving
noise and are therefore random variables, even when the initial conditions are
deterministic. For random initial conditions \(U_0\) and \(a_0\), we write
\[
     \text{Law}\bigl(\lambda_T^U(U_0)\bigr)
    \quad\text{and}\quad
    \text{Law}\bigl(\lambda_T^a(a_0)\bigr)
\]
for their probability laws on \(\mathbb R\). 

\subsection{Stationary SPDE reduction}


\begin{theorem}\label{wasserstein:spde} Let $U^*$ be distributed according to the invariant measure $\mu^U$ of the rescaled SPDE and let $U$ be the corresponding stationary solution. Moreover, let $a_0:=P_c U^*$. Under the assumptions of Theorem \ref{thm:approximation}, \ref{thm:linear} and \ref{attractivity} we have for every fixed $T>0$ that
\begin{align}\label{conv:w}
    \cW_{\mathrm{tr}}(\operatorname{Law}(\lambda_T^U(U^*)), \operatorname{Law}(\lambda_T^a(P_c U^*))) \to 0 \text{ as } \varepsilon \to 0. 
\end{align}
\end{theorem}

\begin{proof}
By a slight abuse of notation we set
\[ \cU_T :=\cU_{U^*}(T)  \text{ and } \cS_T:=\cS^a_{P_cU^*}(T).\]
Consequently 
\[ \lambda^U_T(U^*)=\frac{1}{T}\log \|\cU_{U^*}(T)\|_{\cL(X)}  \quad \text{ and }  \quad \lambda^a_T(P_cU^*)=\frac{1}{T} \log \|\cS_T \|_{\cL(\cN)}. \]
By the definition of the truncated Wasserstein distance, recall Definition \ref{def:w}, we have
\[  \cW_{tr}(\cL(\lambda_T^U(U^*)), \cL(\lambda_T^a(P_c U^*))) \leq \E [ 1 \wedge | \lambda^{U}_T(U^*) -\lambda^a_T(P_cU^*)  | ] \]
and we have to show that the right hand side converges to $0$ as $\varepsilon\to 0$. 
We set $A:= \| \cU_T\|_{\cL(X)}$ and $B:=\|\cS_T \|_{\cL(\cN)}$. 
We have
\begin{align*}
    \| V(T;V_0)\| \leq \| V(T;V_0) -\varphi(T;P_cV_0)\| + \|\varphi(T;P_cV_0)\| \leq K_X + \|\varphi(T;P_cV_0)\|.
\end{align*}
Since $P_c$ is an orthogonal projection on $\cN$, we have that $\| P_c V_0\|\leq 1$ and therefore $\| \varphi(T;P_cV_0)\|\leq B$. Taking the supremum over $\|V_0\|_X=1$ entails
\[ A \leq B + K_X(T). \]
On the other hand, since $\cN$ is finite dimensional there exists a $v_0\in \cN$ with $\|v_0\|_X=1$ such that $\| \cS_T v_0 \|=B$. Therefore
\[ A\geq \| \cU_T v_0 \| \geq \| \cS_T v_0\| - \| \cU_T v_0 - \cS_T v_0 \| \geq B - K_{\cN}(T). \]
In total,
\begin{align}\label{ineq:ftle} B- \cK_{\cN}(T) \leq A \leq B + K_X(T). 
\end{align}
We further set
\[ R_T:=B^{-1}=e^{-\lambda^a_T(P_cU^*) }. \] Note that $B>0$ since the flow $\cS$ is invertible on the finite-dimensional space $\cN$. 
From the upper bound in \eqref{ineq:ftle} we derive
\begin{align*}
    \frac{A}{B} \leq 1 + K_X(T) R_T,
\end{align*}
so taking the logarithm and dividing by $T$ leads to
\begin{align*}
    ( \lambda^U_T -\lambda^a_T )^+ \leq \frac{1}{T} \log (1+ K_X(T)R_T) \leq \frac{1}{T} K_X(T) R_T.
\end{align*}
We now derive a lower bound. To this aim, we introduce the event
\[\cE :=\{ K_{\cN}(T) R_T\leq 1/2 \}. \]
Therefore, we have the lower bound of \eqref{ineq:ftle} on $\cE$
\[ A \geq B (1-K_{\cN}(T)R_T ) \geq\frac{1}{2}B. \]
Again, taking the logarithm and dividing by $T$ entails
\begin{align*}
    ( \lambda^a_T - \lambda^U_T )^+ \leq\frac{1}{T} [-\log ( 1- K_{\cN}(T)R_T  ) ] \leq \frac{2}{T}K_{\cN}(T) R_T,
\end{align*}
where we used the inequality $-\log(1-x)\leq 2 x$ for $x\in(0,1/2)$. 
In conclusion, we obtain that
\[ | \lambda^U_T -\lambda^a_T | \leq\frac{1}{T} ( K_X(T) + 2 K_{\cN}(T) ) R_T,  \]
which leads to 
\begin{align}\label{truncated:exp}
    \E [ 1 \wedge |\lambda^U_T -\lambda^a_T| ] & \leq \E [1 \wedge \frac{1}{T} ( K_X(T) + 2 K_{\cN}(T) ) R_T ] + \P(\cE^c)  \\
    & \leq \E [1 \wedge \frac{1}{T} ( K_X(T) + 2 K_{\cN}(T) ) R_T ] + 2\E [1 \wedge K_{\cN}(T) R_T. ]
\end{align}
Here we used that 
\begin{align*}
    \P(\cE^c) =\P(2K_{\cN}(T) R_T >1) &=\E[1_{\{2K_{\cN}(T)R_T>1\}}] \leq \E [1 \wedge 2K_{\cN}(T)R_T ]\\
    & \leq 2 \E[ 1 \wedge K_{\cN}(T)R_T ].
\end{align*}
We now show that $R_T=\cO_{\log}(1)$. This follows estimating the operator norm of the linearized amplitude equation \eqref{e:AE}. We get that
\[ R_T = \|\cS_T\|^{-1}_{\cL(\cN)} \leq \exp \Big( \int_0^T \|\txtD H a(S) \|\txtd S  \Big). \]
Since $H$ is cubic, we know that $\|\txtD H(z) \|\leq C (1+\|z\|^2)$, meaning that
\[ \log(1+R_T) \leq \log 2 + C \int_0^T(1+\|a(S)\|^2)\txtd S. \]
Since $a_0=P_cU^*$ we further get using Theorem \ref{attractivity}
\[ \E a_0 \leq \E \|U^*\|_X =\int_X \|u\|^q \mu^U(\txtd u)<\infty. \]
Therefore 
\[ \sup\limits_{0<\varepsilon\leq \varepsilon_0} \sup\limits_{0\leq S\leq T} \E \|a(S)\|^2<\infty,  \]
which leads to 
\[ \sup\limits_{0<\varepsilon\leq \varepsilon_0} \E \log(1+R_T)<\infty, \] so $R_T =\cO_{\log}(1)$ as claimed. \\

We further recall that by Theorem \ref{thm:linear}, we have 
\[\|V_s(T)\|\leq e^{-cT\varepsilon^{-2}} + \varepsilon \cO_{\log}(1)\]
and
\[
\sup_{\|V_0\|=1, T\in[0,T_0]} \| V_c(T) -\varphi(T) \|\leq \varepsilon^{1-}\cO_{\log}(1). \]
Now, Lemma \ref{ordnung} implies that
\[ K_X(T)R_T =\cO(\varepsilon^{-cT/\varepsilon^2} +\varepsilon^{1-})\cO_{\log}(1)  \]
and 
\[K_{\cN}R_T=\cO(\varepsilon^{1-})\cO_{\log}(1) .\]
By Lemma \ref{lem:truncWlogMom} we have that
\[ \E[1\wedge K_X(T) R_T  ] \to 0 \]
and 
\[ \E[ 1 \wedge K_{\cN}R_T ] \to 0  \]
as $\varepsilon\to 0$, which proves the statement due to \eqref{truncated:exp}. 

\qed
\end{proof}

\subsection{Continuity of the laws of the FTLEs in the truncated Wasserstein distance}

We discuss our amplitude equation, recall \eqref{e:AE} 
\[
\txtd a= H(a)\txtd T + \sigma\varepsilon^{-2} \txtd \tilde{W}_c, 
\]
where $H$ is given by \eqref{h}, 
and its linearization around a solution $a$  
\[
\txtd \varphi= \txtD H(a) \varphi \txtd T. 
\]
We denote, as before, by $(\cS^a_T)_{T\geq 0}$ its solution operator and recall the following properties of the cubic term $H$ which fold for every $x,y\in\cN$:
\begin{align}\label{pr:h}
    & \langle x-y, H(x) - H(y) \rangle \leq C \| x-y\|^2\\
    & \| \txtD H(x)\| \leq C (1+ \|x\|^2)\\
    & \|  \txtD H(x) -\txtD H(y) \| \leq C (1+ \|x\| +\|y\| ) \|x-y\|.
\end{align}
Based on this, we obtain the following stability statement.
\begin{lemma}\label{diff}
Let $a,b$ be two solutions of \eqref{e:AE} with initial data $a_0,b_0\in \cN$. Then, for every $T_0>0$ there exists a constant $C>0$ such that 
for the difference of the two solutions 
we have 
\[\sup_{T\in[0,T_0]}\|a(T)-b(T)\| \leq e^{CT_0}\|a_0-b_0\|.
\]
\end{lemma}
\begin{proof}
    Setting $d:=a-b$ we obtain the following ODE
    \[\partial_t d =H(a)-H(b). \] Taking the inner product with $d$, we get based on \eqref{pr:h}
    \[ \frac{1}{2}\frac{\txtd}{\txtd t} \|d\|^2 \leq C \|d\|^2. \]
    Gronwall's inequality proves the claim.
\end{proof}

\begin{lemma}[Continuity of the FTLEs]\label{continuity:ftle} For every $T_0>0$ there exist constants $C_1,C_2>0$ such that for $0<T\leq T_0$ 
\begin{align}\label{stability:ftle}
    | \lambda^a_T(a_0) - \lambda^b_T(b_0)| \leq K_T (a,b) \|a_0 -b_0\|,
\end{align}
    where 
    \begin{align}\label{K}
        K_T(a,b):=\frac{C_1}{T} \exp \Big( C_2 \int_0^T(1+\|a(S)\|^2 +\|b(S)\|^2) \txtd S  \Big).
    \end{align}
\end{lemma}
\begin{proof}
    The evolution family $S^a_{T,S}$ for $0\leq S \leq T$ corresponding to the linearization of \eqref{e:AE} satisfies 
    \begin{align}\label{est:flow} \|S^a_{T,S}\| \leq \exp \Big( C \int_S^T (1+\|a(R)\|^2 \txtd R) \Big). 
    \end{align}
By the variation of constants formula, we get the following representation for the difference of two solution operators \cite{Yagi}
    \[ \cS^a_T - \cS^b_T = \int_0^T S^a_{T,S} [\txtD H(a(S)) -\txtD H(b(S)) ] S^b_{S,0} \txtd S.\]
Using Lemma \ref{diff} and \eqref{pr:h}, this further leads to 
\begin{align*}
    \| \cS^a_T -\cS^b_T\| &\leq C \|a_0-b_0\| \int_0^T (1+\|a(S)\| + \|b(S)\| )\txtd S \exp \Big( \int_0^T (1+\|a(S)\|^2 + \|b(S)\|^2) \txtd S \Big)\\
    & \leq C \|a_0-b_0\|  \exp \Big( \tilde{C} \int_0^T (1+\|a(S)\|^2 + \|b(S)\|^2) \txtd S \Big),
\end{align*}
with a constant $\tilde{C}>0$.
Furthermore, using that $\|\cS^a_T\| -\|\cS^b_T \| \leq \| \cS^a_T -\cS^b_T\|$ we get 
\[ \|\cS^a_T\| -\|\cS^b_T \| \leq C \|a_0-b_0\|  \exp \Big( \int_0^T (1+\|a(S)\|^2 + \|b(S)\|^2) \txtd S \Big). \]
Now, we use the inequality \[ |\log x - \log y | \leq |x-y|\Big( \frac{1}{x} +\frac{1}{y} \Big), \quad x, y>0 \]
together with the bound 
\[ \| \cS^a_T \|^{-1} \leq \| (\cS^a_T)^{-1} \| \leq \exp \Big( C \int_0^T (1+\|a(R)\|^2) \txtd R \Big).  \]
Keeping this in mind and dividing by $T$ proves the claim. 
\end{proof}\\

In order to prove the continuity of the laws of the FTLEs with respect to the truncated Wasserstein distance, we first introduce the past sigma algebra generated by the two-sided Wiener process $(\tilde{W}^c_T)_{T\in \R}$ given by 
\[ \cF^0_{-\infty} =\sigma( \tilde{W}^c_T -\tilde{W}^c_S : -\infty< S \leq T \leq 0 ).  \]
\begin{theorem}[Continuity of the laws of the FTLEs I]\label{cont:1} Let $a_0, b_0$ be $\cN$-valued, $\cF^0_{-\infty}$-measurable random variables. Further, let $\tilde{a_0}, \tilde{b_0}$ be random variables such that $\operatorname{Law}(\tilde{a_0})=\operatorname{Law}(a_0)$, $\operatorname{Law}(\tilde{b_0})=\operatorname{Law}(b_0)$ and 
\[ \E [ 1 \wedge \|\tilde{a_0} -\tilde{b_0}  \|] =\cW_{tr}(\text{Law}(a_0),\text{Law}(b_0)  ).\]
Let $\tilde{a}, \tilde{b}$ be two solutions of \eqref{e:AE} starting from $\tilde{a_0}$ and $\tilde{b_0}$, respectively. Assume that 
\begin{align}\label{ass:moments}\E K_T(\tilde{a},\tilde{b} )^2 \leq M_T <\infty. 
\end{align}
    Then,
    \begin{align}\label{c:wasserstein}
        \cW_{\mathrm{tr}}(\operatorname{Law}( \lambda^a_T(a_0) ), \operatorname{Law}(\lambda^a_T(b_0) )) \leq (1+ M^{1/2}_T) \cW_{\mathrm{tr}}( \operatorname{Law}(a_0), \operatorname{Law}(b_0) )^{1/2}.
    \end{align}
\end{theorem}
\begin{proof}
  By Lemma \ref{continuity:ftle}, we have

    \begin{align*}
        \cW_{\mathrm{tr}}(\operatorname{Law}( \lambda^a_T(a_0) ), \operatorname{Law}(\lambda^a_T(b_0) )) &\leq \E [ 1 \wedge |\lambda^a_T(\tilde{a_0}) -\lambda^a_T(\tilde{b_0})| ]\\
        & \leq \E [1 \wedge K_T(\tilde{a},\tilde{b}) \|\tilde{a_0} -\tilde{b_0}\| ]\\
        & \leq \E [ (1+K_T(\tilde{a},\tilde{b})) (1\wedge \|\tilde{a_0} -\tilde{b_0} \|) ]\\
        & \leq \Big( \E [1+K_T(\tilde{a},\tilde{ b})]^2 \Big)^{1/2} \Big(\E[ 1\wedge \|\tilde{a_0} -\tilde{b_0} \|^2 ]\Big)^{1/2},
    \end{align*}
    where we used the inequality $1\wedge xy \leq (1+x) (1\wedge y)$ for $x,y\geq 0$ together with Cauchy Schwarz. 
    Assumption \eqref{ass:moments} entails
    \[ \cW_{\mathrm{tr}}(\operatorname{Law}( \lambda^a_T(a_0) ), \operatorname{Law}(\lambda^a_T(b_0) )) \leq (1+ M^{1/2}_T) \cW_{\mathrm{tr}}( \operatorname{Law}(a_0), \operatorname{Law}(b_0) )^{1/2}, \]
    as claimed. 
\end{proof}

We further check under which conditions, Assumptions \ref{ass:moments} is satisfied. 

\begin{lemma}[Exponential moments]\label{exp:moments}
Since
    \begin{align}\label{diss:h}
        \langle H(x), x\rangle \leq c_0 - c_1 \|x\|^4 + c_2 \|x\|^2, \quad c_1>0,
    \end{align}
    for every $T, \kappa,\eta>0$ there exists a constant $C=C(T,\kappa,\eta)>0$ such that the solution $a $ of \eqref{e:AE} with initial datum $a_0$ satisfies 
    \begin{align}\label{mom:a}
        \E \exp \Big( \kappa \int_0^T \|a(S)\|^2\txtd S \Big) \leq C \E^{\eta \|a_0\|^2}.
    \end{align}
\end{lemma}
\begin{proof}
    Setting $R_T:=\|a(T)\|^2$ and applying It\^o's formula obviously entails
    \[ \txtd R_T = 2\langle a(T), H(a(T))\rangle \txtd T + \sigma^2 \varepsilon^{-4} \text{tr}Q_c \txtd T + 2\sigma\varepsilon^{-2}\langle a(T), \txtd \tilde{W}^c_T\rangle.  \]
    We now apply It\^o's formula to 
    \[ Y_T :=\exp \Big(  \eta R_T + \kappa \int_0^T R_S \txtd S \Big)\]
    which gives 
    \begin{align*}
        \txtd Y_T& = Y_T [ 2\eta \langle a(T), H(a_T)\rangle +\eta \sigma^2 \varepsilon^{-4} \text{tr}Q_c + 2\eta^2 \sigma^2 \varepsilon^{-4}\langle Q_c a(T), a(T)\rangle  + \kappa \|a(T)\|^2 ] \txtd T\\
        &+2\eta \sigma\varepsilon^{-2}Y_T \langle a(T), \txtd \tilde{W}^c_T\rangle.
    \end{align*}
    We consider the drift term above
    \[ \cD(T):=2\eta \langle a(T), H(a_T)\rangle +\eta \sigma^2 \varepsilon^{-4} \text{tr}Q_c + 2\eta^2 \sigma^2 \varepsilon^{-4}\langle Q_c a(T), a(T)\rangle  + \kappa \|a(T)\|^2 \] and notice that due \eqref{diss:h} we can bound it by
    \[\cD \leq c_0 -2\eta c_1 \|a\|^4 +(2 \eta c_2+ 2 \eta^2 \sigma^2 \varepsilon^{-4} \|Q_c\| +\kappa) \|a\|^2 \leq C_{\eta,\kappa}.
    \]
    For $\tau_n:=\inf\{ T\geq 0 : \|a(T)\|\geq n \}$, we conclude 
    \[ \E (Y_{T\wedge\tau_n}) \leq \E e^{\eta\|a_0\|^2} + C_{\eta,\kappa} \int_0^T\E (Y_{S\wedge\tau_n})\txtd S. \]
    Gronwall's inequality entails
    \[ \E Y_{T\wedge\tau_n} \leq e^{C_{\eta,\kappa}T} \E^{\eta \|a_0\|^2}. \]
    Since $\tau_n\uparrow \infty$ a.s. and using that $Y_T \geq \exp\Big( \kappa \int_0^T \|a(S)\|^2 \txtd S \Big)$ proves \eqref{mom:a}.
\end{proof}

\begin{remark}
\begin{itemize}
    \item   Note that by Cauchy Schwarz and Lemma \ref{exp:moments} it holds that
    \begin{align*} \E K_T(a,b)^2 &\leq \frac{C}{T^2} \E\exp\Big(  2C \int_0^T (1+ \|a(S)\|^2 +\|b(S)\|^2 )\txtd S\Big) \\
    & \leq C_T \Big(\E \exp\Big(2C \int_0^T(1+\|a(S)\|^2) \txtd S  \Big)\Big)^{1/2}  \Big(\E\exp\Big( 2C \int_0^T(1+\|b(S)\|^2) \txtd S  \Big)\Big)^{1/2}\\
    & \leq C_T (\E e^{\eta \|a_0\|^2})^{1/2} (\E e^{\eta \|b_0\|^2} )^{1/2}.
    \end{align*}
 \item   If $a_0$ is distributed according to the invariant measure of the AE, then 
    \[ \E e^{\eta \|a_0\|^2} <\infty.\]
  \item  For $b_0 =P_c U^*$, onr additionally needs to impose that 
    \[ \sup\limits_{0<\varepsilon\leq \varepsilon_0} \int_X e^{\eta \|P_c u\|^2 } \mu^U(\txtd u)<\infty. \]
    \end{itemize}
\end{remark}

In order to avoid the existence of exponential moments, we state the following result. We first denote
\[ I_T(a):=\int_0^T \|a(S)\|^2\txtd S\] and observe that~\eqref{K} rewrites as
\begin{align}\label{factor:k}
K_T(a,b)&=\frac{C_1}{T} e^{C_2T} e^{C_2I_T(a)}e^{C_2 I_T(b)} \nonumber \\
& \leq C_T(a) + C_T(b),
\end{align}
where
\begin{align}\label{CT}
    C_T(a):=\frac{ C_1 e^{C_2T} }{T} \exp\Big( 2C_2 \int_0^T \|a(S)\|^2\txtd S \Big).
\end{align}
\begin{theorem}[Continuity of the laws of the FTLEs II]\label{contlaws} Let $a_0, b_0$ be $\cN$-valued, $\cF^0_{-\infty}$-measurable random variables.~Further, let $\tilde{a_0}, \tilde{b_0}$ be random variables such that $\operatorname{Law}(\tilde{a_0})=\operatorname{Law}(a_0)$, $\text{Law}(\tilde{b_0})=\operatorname{Law}(b_0)$ and 
\[ \E [ 1 \wedge \|\tilde{a_0} -\tilde{b_0}  \|] =:\delta>0.\]
Let $\tilde{a}, \tilde{b}$ be two solutions of \eqref{e:AE} starting from $\tilde{a_0}$ and $\tilde{b_0}$, respectively. Assume that 
    \begin{align}\label{new:ass:c}
        L_T:=\E[ \log(1+C_T(\tilde{a})) ] +\E[\log(1+C_T(\tilde{b}))]<\infty.
    \end{align}
    Then 
    \begin{align}\label{continuity:2}
        \cW_{\mathrm{tr}}( \operatorname{Law}(\lambda^a_{T}(a_0), \operatorname{Law}(\lambda^b_T(b_0) ) )) \leq\frac{L_T}{\log(1+\delta^{-1/2})} +2 \delta + 2\sqrt{\delta}.
    \end{align}
\end{theorem}

\begin{proof}
    We set $D:=\|a_0-b_0\|$. As seen in Theorem~\ref{cont:1} we have using~\eqref{factor:k}
    \begin{align*}
        \cW_{\mathrm{tr}}( \operatorname{Law}(\lambda^a_{T}(a_0), \operatorname{Law}(\lambda^b_T(b_0) ) ))  &\leq \E [ 1\wedge K_T(\tilde{a},\tilde{b})D ]\\
        & \leq \E[1\wedge C_T(\tilde{a})D] + \E[1\wedge C_T(\tilde{b})D ], 
    \end{align*}
    where we used the inequality $1\wedge(x+y) \leq (1\wedge x) + (1\wedge y)$. Let further $\gamma>0$. Then we have
    \begin{align*}
        \E [1 \wedge ( 1+C_T(\tilde{a}) )D] &\leq \P(C_T(\tilde{a})>\gamma) + \E [1\wedge(1+\gamma) D]\\
        & \leq \frac{ \E[\log( 1+C_T(\tilde{a}))] }{\log(1+\gamma)}   +(1+\gamma) \E[1\wedge D],
    \end{align*}
where we applied Markov's inequality for $1+\log C_T(\tilde{a})$ and the fact that $1\wedge ((1+\gamma)D)\leq (1+\gamma) (1\wedge D)$. Using the same computation for $\tilde{b}$ and taking $\gamma=\delta^{-1/2}$ proves the statement. 
\end{proof}

\begin{remark}\label{suf:cond}
    A sufficient condition for~\eqref{new:ass:c} is 
    \begin{align}\label{mom:c} \E \int_0^T (\|\tilde{a}(S)\|^2+\|\tilde{b}(S)\|^2 )\txtd S<\infty ,
    \end{align}
since obviously
\begin{align*}
    \log (1+ C_T(\tilde{a}) ) \leq \log\Big( 1+C_1\frac{e^{C_2T}}{2T}\Big) + 2C_2\int_0^T \|\tilde{a}(S)\|^2\txtd S.
\end{align*}
Now~\eqref{mom:c} holds since both $\tilde{a}$ and $\tilde{b}$ are $\cO(1)$. 
\end{remark}

In conclusion we can establish the following result.

\begin{theorem}\label{thm:conv:wasserstein}
    Assume that the conditions of Theorem~\ref{thm:conv:w} and~\ref{wasserstein:spde} are satisfied. Let $\mu^U$ be an invariant measure of the SPDE~\eqref{e:SPDE}. Let further $T>0$, $\lambda^U_T(\mu^U)$ be the FTLE of the SPDE starting in an initial datum distributed according to $\mu^U$ and $\lambda^a_T(\mu^a)$ be the FTLE of the AE~\eqref{e:AE} starting in an initial datum distributed according to the invariant measure $\mu^a$. Then 
    \begin{align}\label{conv:wasserstein}
        \cW_{\mathrm{tr}}(\operatorname{Law}(\lambda^U_T(\mu^U)), \operatorname{Law}(\lambda^a_T(\mu^a)) )\leq \frac{L_T}{\log(1/\varepsilon)} \to 0 \text{ as }\varepsilon \to 0. 
    \end{align}
\end{theorem}
\begin{proof}
    By Theorem~\ref{wasserstein:spde}, we know that 
    \[  \cW_{\mathrm{tr}}(\operatorname{Law}(\lambda^U_T(\mu^U)), \operatorname{Law}(\lambda^a_T(\overline{\mu} ) )\to 0 \text{ as }\varepsilon \to 0, \]
    recalling that $\overline{\mu}=(P_c)_*\mu^U$.
    Furthermore, Theorem~\ref{thm:conv:w} implies that  \[\cW_q ( \overline{\mu} , \mu^a )=\cO(\varepsilon^{1-}). \]

We choose two initial data $a_0$ distributed according to $\overline{\mu}$ respectively $\mu^a $ and choose a coupling such that 
\[ \E [1\wedge \| a_0 - b_0\|]=\delta \to 0. \]
which is possible by Theorem~\ref{wasserstein:spde}.~Moreover Theorem~\ref{thm:conv:w}  implies that 
\[ \delta \leq \cW_q( \overline{\mu},\mu^a )\leq C_\kappa \varepsilon^{1-\kappa}, \]
for a small $\kappa>0$. 
For the corresponding solutions $a$ and
$b$ we know that \[
  \sup_{0<\varepsilon\leq\varepsilon_0}
  \mathbb E\int_0^T
  \bigl(\|a(S)\|^2+\|b(S)\|^2\bigr) \txtd S
  <\infty.
\]
Therefore, the sufficient condition in Remark~\ref{suf:cond} is satisfied, so we can apply  Theorem~\ref{contlaws} to derive
\[ \cW_{\mathrm{tr}} ( \operatorname{Law}(\lambda^a_T(\overline{\mu} ), \operatorname{Law} (\lambda^a_T(\mu^a)   )) \to 0. \]
In conclusion
\begin{align*}  & \cW_{\mathrm{tr}}(\operatorname{Law}(\lambda^U_T(\mu^U)), \operatorname{Law}(\lambda^a_T(\mu^a)) ) \\
& \leq  \cW_{\mathrm{tr}}(\operatorname{Law}(\lambda^U_T(\mu^U)), \operatorname{Law}(\lambda^a_T(\overline{\mu} ))) +  \cW_{\mathrm{tr}}(\operatorname{Law}(\lambda^a_T(\overline{\mu}), \operatorname{Law}(\lambda^a_T(\mu^a)) ) \to 0 .  
\end{align*}
The convergence rate is given by~\eqref{continuity:2}. Since $\delta\leq C_\kappa \varepsilon^{1-\kappa}$ this implies that
\[ \log(1+\delta^{-1/2}) \geq\frac{1-\kappa}{2}\log(1/\varepsilon) -\frac{1}{2}\log C_\kappa, \]
proving the claim, since the other terms in~\eqref{continuity:2} converge faster to zero. 
\end{proof}

\subsection{Wasserstein approximation of FTLEs}
For any Borel set $A\subseteq\R$ we define the open $\eta$-neighboorhood as $A_\eta := \{x : d(x,A)<\eta\}$ and the $\eta$-interior as 
 $A_{-\eta}:= \{x\in A : d(x,A^c)<\eta\}  $ where $d(x,\emptyset):=\infty$. 

 \begin{lemma}\label{lem:p} Let $X,Y$ be two real-valued random variables. Then for every Borel set $A\subseteq \R$ and $0<\eta\leq 1$ we have

 \[ \P(Y\in A_{-\eta}) -\frac{ \cW_{\mathrm{tr}}(\operatorname{Law}(X), \operatorname{Law}(Y)) }{\eta} \leq \P(X\in A)   \]
 and 
 \[ \P(X\in A  ) \leq \P(Y\in A_\eta) +\frac{\cW_{\mathrm{tr}}(\operatorname{Law}(X),\operatorname{Law}(Y))}{\eta}. \]
     
 \end{lemma}

\begin{proof}
Since $0<\eta\leq 1$ we have
\[ \chi_{\{|x-y|\geq \eta\}}\leq \frac{1\wedge|x-y|}{\eta} \]
and therefore
\[ \P(|X-Y|\geq \eta)\leq\frac{1}{\eta} \E  |X-Y| \wedge 1 . \]
Obviously
\begin{align*}
\P (X\in A) 
&\geq \P(Y\in A_{-\eta} ,\ |X-Y|\leq \eta) \\  & \geq 1- \P(Y \not\in A_{-\eta}) - \P( |X-Y| > \eta) \\ 
 & = \P(Y \in A_{-\eta}) -  \frac1{\eta}\E|X-Y|\wedge1
\end{align*}
and 
\begin{align*}
\P (X\in A) 
&\leq \P(X\in A ,\ |X-Y|\leq \eta) +  \P(X\in A ,\ |X-Y| > \eta)
\\  & \leq \P(Y \in A_\eta ,\ |X-Y|\leq \eta) +  \P(|X-Y| > \eta).
\end{align*}
Taking the infimum over all couplings proves the statement.
\end{proof}

\begin{theorem}[Change of signs in the FTLEs]\label{sign:w}
    Let $T>0$, $\lambda^U_T$ and $\lambda^a_T$ the FTLEs of the SPDE respectively AE. Assume that the conditions of Theorem~\ref{thm:conv:wasserstein} are satisfied, i.e. 
    \[ w_\varepsilon:=\cW_{\mathrm{tr}}(\operatorname{Law}(\lambda^U_T(\mu^U)), \operatorname{Law}(\lambda^a_T(\mu^a)) \to 0 \text{ as } \varepsilon\to 0. \] Then for every $0<\eta\leq 1$  we have
    \begin{align} 
        \P( \lambda^a_T <-\eta ) -\frac{w_\varepsilon}{\eta} \leq \P(\lambda^U_T<0) \leq \P( \lambda^a_T <\eta ) +\frac{w_\varepsilon}{\eta}
     \end{align}
    and
    \begin{align} 
        \P( \lambda^a_T>\eta ) -\frac{w_\varepsilon}{\eta} \leq \P(\lambda^U_T>0) \leq \P(\lambda^a_T>-\eta) +\frac{w_\varepsilon}{\eta}. 
    \end{align}
\end{theorem}

\begin{proof}
    This immediately follows from Lemma \ref{lem:p} taking $A:=(-\infty,0)$ respectively $A:=(0,\infty)$. 
\end{proof}\\

As a consequence of Theorem \ref{sign:w} we derive
\[ \P(\lambda^a_T<0 ) \leq \liminf_{\varepsilon\to 0} \P( \lambda^U_T<0) \leq \limsup\limits_{\varepsilon\to 0 } \P(\lambda^U_T<0) \leq \P(\lambda^a_T\leq 0)  \]
respectively
\[ \P( \lambda^a_T>0 ) \leq \liminf_{\varepsilon\to 0 } \P(\lambda^U_T>0) \leq \limsup\limits_{\varepsilon\to 0 } \P(\lambda^U_T>0) \leq \P(\lambda^a_T\geq 0) .\]

This will be applied in the next section to detect a phase transition for the Swift-Hohenberg equation.  
\section{Examples}\label{sec:5}

We consider the stochastic Swift-Hohenberg equation \begin{align}\label{sw:h}
\txtd u = [-(1+\Delta)^2 u + \alpha\varepsilon^2 u -\beta\varepsilon^2 \partial_x u -u^3]~\txtd t + \sigma\epsilon^2 \txtd W_t 
\end{align}
on the one-dimensional torus $\T$. We equip $L^2(\T)$ with the inner product 
\[ \langle u, v \rangle =\frac{1}{\pi} \int_0^{2\pi} u(x) v(x)\txtd x \]
such that
\[ \cN=\text{Ker}(-(1+\Delta)^2)=\text{span}\{\sin, \cos\}. \]
The eigenvalues of the operator $A:=-(1+\Delta)^2$ are $\lambda_k:=-(1-k^2)^2$ for $k\in \Z$. 
For the linear part
of the energy estimates, we use the Gelfand triple
\[
    H^2(\T)\hookrightarrow L^2(\mathbb T)
    \hookrightarrow H^{-2}(\mathbb T).
\]
We estimate the cubic term in the duality between
$L^{4/3}(\mathbb T)$ and $L^4(\mathbb T)$. For $u,v\in L^4(\mathbb T)$,
\[
    \|u^3\|_{L^{4/3}}=\|u\|_{L^4}^3,
    \qquad
    \big\langle -u^3+v^3,u-v\big\rangle_{L^{4/3},L^4}
    \le -\frac14\|u-v\|_{L^4}^4.
\]
The second inequality follows from
$(r^3-s^3)(r-s)\ge \frac14|r-s|^4$ for $r,s\in\mathbb R$.\\

Rescaling $u(t,x)=\varepsilon U(\varepsilon^2 t,x)$ leads to 
\begin{align}\label{sh}
     \txtd U =[\varepsilon^{-2} A U +\alpha U-\beta \partial_x U - U^3 ]\txtd T +\sigma \txtd \tilde{W}_T, 
\end{align}

for a rescaled Brownian motion $(\tilde{W}_T)_{T\geq 0}$. Consequently
\[ U_c(T,x) = a_1(T) \cos x + a_2(T) \sin x, \]
for coefficients $a_1, a_2$. Setting $a=(a_1,a_2)^T$, one obtains that \[ P_c(U_c^3) = \frac{3}{4}|a|^2 U_c ~~\text{ and }~~ -\beta\partial_x U_c = \beta a_1 \sin x -\beta a_2 \cos x. \] 
Therefore the amplitude equation is given by 
\begin{align}\label{ae:e}
\txtd a = \Big[\left(\begin{matrix} \alpha  &  -\beta\\
 \beta & \alpha  
\end{matrix} \right) a     - \frac{3}{4} a |a|^2 \Big]\txtd T
+ \sigma\txtd B_T, 
\end{align}
for a two-dimensional Brownian motion $(B_T)_{T\geq 0}=(B^1_T, B^2_T)_{T\geq 0}$. 
Equivalently, setting $A_c:=\frac{1}{2}(a_1-ia_2)$ and $U_c =A_c e^{ix} + \overline{A_c e^{ix}}$, one obtains the complex-valued AE
\[
\txtd A_c = [(\alpha - i \beta) A_c     -3A_c |A_c|^2]~\txtd T  
+ \frac{\sigma}{2} (\txtd B^1_T -i \txtd B^2_T). \]
It is known that the deterministic counterpart of~\eqref{ae:e} undergoes a Hopf bifurcation for $\alpha>0$. However, in the stochastic case, we have synchronization by noise.
\begin{theorem}\label{ae:neg}
    For every $\alpha\in\R$ the top Lyapunov exponent of \eqref{ae:e} is negative. However, there is a change of stability, 
    i.e.
\begin{equation}
    \begin{cases}
        &\lambda^a_T \leq \alpha <0 \text{ a.s. if } \alpha<0\\
        & \P(\lambda^a_T>0)>0 \text{ if  }\alpha>0.
    \end{cases}
    \end{equation}
\end{theorem}
\begin{proof}
    This follows from \cite[Theorem C]{DELR:18} respectively \cite[Proposition 5.4]{DELR:18}. 
\end{proof}
\begin{remark}
We note that for \(\alpha>0\), the maxima of $\rho$ lie on the deterministic attracting circle, although the stochastic dynamics is not confined to that circle.

\end{remark}
\begin{lemma}
    The stationary density of \eqref{ae:e} is given by
    \[ \rho(z)=Z^{-1} \exp\Big(\frac{\alpha |z|^2 - \frac{3}{8} |z|^4 }{\sigma^2}\Big), \]
    for $z\in\R^2$ and a normalizing constant $Z>0$. 
    In particular, $\rho$ has moments of every order.
\end{lemma}

Moreover, Assumption \ref{ass:m} holds with $q=2$ by \cite[ Theorem 2.1(3)]{W:20}, since after removing the rotation the drift is globally one-sided Lipschitz and strictly dissipative for pairs of points sufficiently far apart.

\begin{theorem}[Finite-time Lyapunov exponents across a Hopf bifurcation]
\label{thm:swift-hohenberg-ftle}
 Let \(U\) be the rescaled solution
of \eqref{sh}, started from any invariant law
\(\mu^U\). Let \(a\) solve the amplitude equation
\eqref{ae:e} with initial law \(\mu^a\). Denote the corresponding finite-time Lyapunov
exponents by \(\lambda_T^{U}\) and \(\lambda_T^a\). If \(\alpha<0\), then
\[
  \lambda_T^{U}\le \alpha<0
  \qquad\text{almost surely}.
\]
If \(\alpha>0\), then for every invariant law of
\(\mu^U\) of~\eqref{sh}
\[
  \liminf_{\varepsilon\downarrow0}
    \mathbb P\bigl(\lambda_T^{U}>0\bigr)
  \ge \mathbb P\bigl(\lambda_T^a>0\bigr)>0 .
\]
\end{theorem}

\begin{proof}
For \(\alpha<0\), let \(V\) solve the linearized SPDE along
\(U\). Since \(A\) is non-positive, we obviously have
\[
  \frac12\frac{\mathrm d}{\mathrm d T}\|V(T)\|_{L^2}^2
  = \varepsilon^{-2}\langle AV(T),V(T)\rangle
    +\alpha\|V(T)\|_{L^2}^2
    -3\|U(T)V(T)\|_{L^2}^2
  \le \alpha\|V(T)\|_{L^2}^2.
\]
Thus \(\|V(T)\|_{L^2}\le e^{\alpha T}\|V(0)\|_{L^2}\).
Taking the supremum over initial conditions $\|V(0)\|=1$, we get
\(\lambda_T^{U}\le\alpha\). For \(\alpha>0\), Theorem~\ref{thm:conv:wasserstein} gives
\[
  w_\varepsilon :=
  W_{\mathrm{tr}}\!\left(
    \operatorname{Law}(\lambda_T^{U}),
    \operatorname{Law}(\lambda_T^a)
  \right)\longrightarrow0 .
\]
By Theorem~\ref{sign:w}, for every \(0<\eta\le1\),
\[
  \mathbb P\bigl(\lambda_T^{U}>0\bigr)
  \ge \mathbb P\bigl(\lambda_T^a>\eta\bigr)
       -\frac{w_\varepsilon}{\eta}.
\]
Taking the limit as \(\varepsilon\downarrow0\) and then
letting \(\eta\downarrow0\) proves the claim.
The strict positivity of \(\mathbb P(\lambda_T^a>0)\) follows
from Theorem~\ref{ae:neg}.
\end{proof}

\bigskip

For the sake of completeness, we also present an example incorporating a quadratic nonlinearity.~To this aim, we consider the Allen--Cahn SPDE with a Burgers term subject to Dirichlet boundary conditions.~This is given by
\begin{equation}\label{eq:allen-cahn-burgers}
\begin{aligned}
\mathrm du
&=\bigl[(\Delta u + 1) u +\varepsilon^2\alpha u
       +b\,u\partial_xu-\gamma u^3\bigr]\,\mathrm dt
  +\varepsilon^2\sigma\,\mathrm dW_t,\\
u(t,0)&=u(t,\pi)=0,
\end{aligned}
\end{equation}
where $\gamma>0$, $\sigma>0$ and $b\in\mathbb R$. 
Again, we equip $L^2((0,\pi))$ with the inner product 
\[ \langle u, v \rangle =\frac{2}{\pi} \int_0^{\pi} u(x) v(x)\txtd x \]
such that
\[ \cN=\text{Ker}(1+\Delta)=\text{span}\{\sin\}. \]
Writing $U_c=a \sin x$, for a coefficient $a\in\R$ in the slow variables
$u(t)=\varepsilon U(\varepsilon^2t)$, we use the symmetric bilinear
map
\[
B(u,v)=\frac b2\,\partial_x(uv).
\]
Since $A\sin(2x)=-3\sin(2x)$, we have
\[
B(U_c,U_c)=\frac b2a^2\sin(2x),
\qquad
A_s^{-1}B(U_c,U_c)=-\frac b6a^2\sin(2x).
\]
Consequently,
\[
-2P_cB\bigl(U_c,A_s^{-1}B(U_c,U_c)\bigr)
   =-\frac{b^2}{12}a^3 \sin x,
\qquad
-\gamma P_c(U_c^3)=-\frac{3\gamma}{4}a^3 \sin x.
\]
Thus the amplitude equation is
\begin{equation}\label{eq:allen-cahn-burgers-ae}
\mathrm da=(\alpha a-ka^3)\,\mathrm dT+\sigma\,\mathrm d\beta_T,
\qquad
k=\frac{3\gamma}{4}+\frac{b^2}{12},
\end{equation}
where $(\beta_T)_{T\geq 0}$ is a standard Brownian motion.\\

Therefore~\eqref{eq:allen-cahn-burgers-ae} describes the normal form for the stochastic pitchfork bifurcation investigated in~\cite{CDLR17,BEN:23,BlNe:22}.~In conclusion, we obtain. 

\begin{theorem}
Let $a$ be a stationary solution of
\eqref{eq:allen-cahn-burgers-ae}. For each $T>0$, the FTLEs are given by \[
\lambda_T^a
=\alpha-\frac{3k}{T}\int_0^T a(S)^2\,\mathrm dS.
\]
If $\alpha<0$, then $\lambda_T^a\le\alpha<0$ almost surely.
If $\alpha=0$, then $\lambda_T^a<0$ almost surely.
If $\alpha>0$, then
\[
\mathbb P(\lambda_T^a>0)>0
\qquad\text{and}\qquad
\mathbb P(\lambda_T^a<0)>0.
\]
\end{theorem}

\end{document}